\documentclass[11pt]{amsart}
\usepackage[a4paper,margin=1.15in]{geometry}
\usepackage{amsmath,amssymb,amsthm,mathrsfs,enumitem,booktabs}
\IfFileExists{lmodern.sty}{\usepackage[T1]{fontenc}\usepackage{lmodern}}{}
\usepackage[colorlinks=true,linkcolor=blue,citecolor=blue,urlcolor=blue]{hyperref}

\newtheorem{thm}{Theorem}[section]
\newtheorem{prop}[thm]{Proposition}
\newtheorem{lem}[thm]{Lemma}
\newtheorem{cor}[thm]{Corollary}
\theoremstyle{definition}
\newtheorem{defn}[thm]{Definition}
\theoremstyle{remark}
\newtheorem{rem}[thm]{Remark}
\numberwithin{equation}{section}
\newcommand{\Q}{\mathbf{Q}}
\newcommand{\Z}{\mathbf{Z}}
\newcommand{\F}{\mathbf{F}}
\newcommand{\A}{\mathbf{A}}
\newcommand{\PP}{\mathbf{P}}
\newcommand{\cO}{\mathcal{O}}
\newcommand{\cA}{\mathcal{A}}
\newcommand{\cC}{\mathcal{C}}
\newcommand{\cD}{\mathcal{D}}
\newcommand{\cT}{\mathcal{T}}
\newcommand{\fm}{\mathfrak{m}}
\newcommand{\fa}{\mathfrak{a}}
\newcommand{\fb}{\mathfrak{b}}
\newcommand{\fU}{\mathfrak{U}}
\newcommand{\GL}{\mathrm{GL}}
\newcommand{\Sym}{\mathrm{Sym}}
\newcommand{\Spec}{\mathrm{Spec}\,}
\newcommand{\Frob}{\mathrm{Frob}}
\newcommand{\Art}{\mathrm{Art}}
\newcommand{\Nrd}{\mathrm{Nrd}}
\newcommand{\St}{\mathrm{St}}
\newcommand{\tr}{\mathrm{tr}}
\newcommand{\rbar}{\bar r}
\newcommand{\rhobar}{R}
\newcommand{\eps}{\varepsilon}
\newcommand{\om}{\tilde\omega}
\newcommand{\vp}{\varpi}
\newcommand{\sq}{\square}
\newcommand{\Rloc}{R_{\mathrm{loc}}}
\newcommand{\hotimes}{\widehat{\otimes}}
\newcommand{\Cs}{\mathcal{C}}
\newcommand{\bT}{\mathbf{T}}

\title[Modularity lifting in multiplicity-free weight]{A modularity lifting theorem for crystalline representations of multiplicity-free weight}
\author{Luis Dieulefait}
\date{22 November 2026}

\begin{document}

\begin{abstract}
Let $F$ be a totally real field and $p\ge 5$ a prime unramified in $F$. We prove that a potentially modular $p$-adic representation of $G_F$ which is crystalline of parallel weight $k$ above $p$, and whose reduction is modular and satisfies the usual Taylor--Wiles hypothesis, is modular, provided that $k$ is \emph{multiplicity-free} for the residual representation: every Serre weight of the local residual representations that occurs in the reduction of the algebraic representation of weight $k$ occurs once and is not Steinberg. This holds for every residual representation when $k\le p$ or $m(p+1)+1\le k\le (m+1)p-m$ for some $1\le m\le (p-1)/2$; in particular when $p+2\le k\le 2p-1$. No potential diagonalizability is assumed, and there is no hypothesis at the places away from $p$. More generally, we prove the same result for potentially crystalline representations of arbitrary regular weight and arbitrary inertial type, under the analogous condition on the reduction of the corresponding locally algebraic type; for crystalline representations of non-parallel weight this condition is implied by an explicit criterion on the $p$-adic digits of the weights, which allows for instance weight $2$ at some embeddings and arbitrary weights up to $p^2$ at the others. The proof compares the automorphic components of the local crystalline deformation rings over $F$ and over a non-solvable extension through their special fibres, using the geometric Breuil--M\'ezard cycles of Caraiani, Emerton, Gee and Savitt.
\end{abstract}

\maketitle

\section{Introduction}

\subsection{The result}
Let $F$ be a totally real field and $p$ an odd prime unramified in $F$. For a place $v\mid p$ let $k_v$ be the residue field and $f_v=[k_v:\F_p]$. For an integer $k\ge 2$ let
\[
W_{k,v}\;=\;\bigotimes_{\tau\colon k_v\hookrightarrow\overline{\F}_p}\Sym^{k-2}\bigl(k_v^2\bigr)\otimes_{k_v,\tau}\overline{\F}_p ,
\]
a representation of $\GL_2(k_v)$; it is the reduction of the algebraic representation of parallel weight $k$. A \emph{Serre weight} at $v$ is an irreducible representation of $\GL_2(k_v)$ over $\overline{\F}_p$. It is \emph{Steinberg} if it is a twist by a character of $\det$ of $\bigotimes_\tau \Sym^{p-1}$. For $\rbar\colon G_{F_v}\to\GL_2(\overline{\F}_p)$ we write $W(\rbar)$ for its set of Serre weights in the sense of \cite{GK}; by \cite{GLS} it is the set predicted by Buzzard, Diamond and Jarvis.

\begin{defn}\label{def:mf}
The weight $k$ is \emph{multiplicity-free for $\rbar$} if every Serre weight in $W(\rbar)$ that is a Jordan--H\"older factor of $W_{k,v}$ occurs in $W_{k,v}$ exactly once and is not Steinberg. The weight $k$ is \emph{multiplicity-free at $v$} if every Jordan--H\"older factor of $W_{k,v}$ occurs exactly once and none is Steinberg.
\end{defn}

\begin{thm}\label{thm:main}
Let $p\ge 5$ be a prime unramified in the totally real field $F$ and let $k\ge 2$. Let $\rho\colon G_F\to\GL_2(\overline{\Q}_p)$ be a continuous representation, unramified outside finitely many places, with reduction $\rhobar$. Assume:
\begin{enumerate}[label=\textup{(\arabic*)}]
\item for every $v\mid p$, $\rho|_{G_{F_v}}$ is crystalline with Hodge--Tate weights $0$ and $k-1$ at every embedding;
\item $\rho$ is potentially modular: $\rho|_{G_{F'}}$ comes from a Hilbert modular form for some finite Galois totally real extension $F'/F$;
\item $\rhobar$ is modular, $\rhobar|_{G_{F(\zeta_p)}}$ is absolutely irreducible, and, if $p=5$, the projective image of $\rhobar|_{G_{F(\zeta_p)}}$ is not isomorphic to $A_5$;
\item for every $v\mid p$, the weight $k$ is multiplicity-free for $\rhobar|_{G_{F_v}}$.
\end{enumerate}
Then $\rho$ is modular: it comes from a Hilbert modular eigenform over $F$ of parallel weight $k$ and level prime to $p$.
\end{thm}

Nothing is assumed at the places away from $p$: there $\rho$ is potentially unramified or potentially an unramified twist of the Steinberg representation, and both cases are treated.

\begin{rem}[On hypothesis (2)]\label{rem:potmod}
At first sight hypothesis (2) may seem hard to verify in the cases where the theorem says something new. If $\rho$ is known to be modular over an extension $F'$ because a modularity lifting theorem applies over $F'$, then, with few exceptions, the same theorem applies directly over $F$. The theorem is not aimed at that situation. Its main application is to representations that belong to a potentially modular compatible system: if one member of a compatible system becomes modular over an extension, then so do all the others, by compatibility. (In the opposite direction, Brauer's theorem is what allows one to construct a compatible system containing a given potentially modular representation \cite{Die04}, \cite[\S 5]{BLGGT}; this is how hypothesis (2) enters the proof.)

This is the situation in the proof of Serre's conjecture by Khare and Wintenberger \cite{KW} and in the recent proof of Serre's conjecture over several real quadratic fields \cite{DFP}. These proofs propagate modularity along chains of congruences between compatible systems (``safe chains''). There the compatible systems are constructed by means of potential modularity in some other characteristic, so each of their members is potentially modular. At each step of the chain the inductive hypothesis is that the reduction modulo $p$ of a member $\rho$ of the system is modular, and what is needed is precisely a modularity lifting theorem, to deduce that $\rho$ itself is modular. In these applications hypothesis (2) therefore holds by construction, whereas a condition on the local behaviour of $\rho$ at $p$ beyond its weight, such as potential diagonalizability, is what cannot be checked when the weight is large.
\end{rem}

\begin{prop}\label{prop:range}
Let $p$ be an odd prime and $k\ge2$. Assume that $k\le p$, or that
\[
m(p+1)+1\;\le\;k\;\le\;(m+1)p-m\qquad\text{for some }1\le m\le\tfrac{p-1}{2}.
\]
Then $k$ is multiplicity-free at every place above $p$, whatever its residue degree.
\end{prop}

For $m=1$ the range is $p+2\le k\le 2p-1$.

\begin{cor}
Let $p\ge 5$ be unramified in $F$ and let $k$ be as in Proposition~\ref{prop:range}. Every $\rho$ satisfying hypotheses \textup{(1)--(3)} of Theorem~\ref{thm:main} is modular.
\end{cor}

For $k\le p$ this is the Fontaine--Laffaille case, which is known. Proposition~\ref{prop:range} is a special case of a criterion for arbitrary, not necessarily parallel, weights (Proposition~\ref{prop:digits}), proved in Section~\ref{sec:weights}.

\subsection{The general case}\label{ss:introgeneral}
Theorem~\ref{thm:main} is the simplest case of a result for potentially crystalline representations of arbitrary regular weight, which we now state. Let $\rho$ be as above, and assume that for every $v\mid p$ the restriction $\rho|_{G_{F_v}}$ is potentially crystalline, with two distinct Hodge--Tate weights $h_\kappa<h_\kappa+k_\kappa-1$ at every embedding $\kappa\colon F_v\to\overline\Q_p$. Its Hodge type $\lambda_v=(h_\kappa,k_\kappa)_\kappa$ and its inertial type $\tau_v$ define a representation of $\GL_2(\cO_{F_v})$,
\[
\sigma(\lambda_v,\tau_v)\;=\;\sigma(\tau_v)\otimes\bigotimes_{\kappa}\bigl(\Sym^{k_\kappa-2}\otimes{\det}^{h_\kappa}\bigr),
\]
where $\sigma(\tau_v)$ is attached to $\tau_v$ by the inertial local Langlands correspondence; see \S\ref{ss:notgeneral}. The Jordan--H\"older factors of its reduction $\overline{\sigma(\lambda_v,\tau_v)}$ are Serre weights at $v$. When $\rho$ is crystalline of parallel weight $k$, this reduction is $W_{k,v}$ up to a twist.

\begin{defn}\label{def:mfgeneral}
Let $\rbar\colon G_{F_v}\to\GL_2(\overline\F_p)$. The pair $(\lambda_v,\tau_v)$ is \emph{multiplicity-free for $\rbar$} if every Serre weight in $W(\rbar)$ that is a Jordan--H\"older factor of $\overline{\sigma(\lambda_v,\tau_v)}$ occurs in it exactly once and is not Steinberg.
\end{defn}

\begin{thm}\label{thm:general}
Let $p\ge5$ be a prime unramified in the totally real field $F$. Let $\rho\colon G_F\to\GL_2(\overline\Q_p)$ be a continuous representation, unramified outside finitely many places, with reduction $\rhobar$. Assume:
\begin{enumerate}[label=\textup{(\arabic*)}]
\item for every $v\mid p$, $\rho|_{G_{F_v}}$ is potentially crystalline with distinct Hodge--Tate weights at every embedding; let $\lambda_v$ and $\tau_v$ be its Hodge type and its inertial type;
\item $\rho$ is potentially modular;
\item $\rhobar$ is modular, $\rhobar|_{G_{F(\zeta_p)}}$ is absolutely irreducible, and, if $p=5$, the projective image of $\rhobar|_{G_{F(\zeta_p)}}$ is not isomorphic to $A_5$;
\item for every $v\mid p$, the pair $(\lambda_v,\tau_v)$ is multiplicity-free for $\rhobar|_{G_{F_v}}$.
\end{enumerate}
Then $\rho$ is modular: it comes from a Hilbert modular eigenform over $F$, of the weight given by the $\lambda_v$, whose local component $\pi_v$ at each $v\mid p$ contains $\sigma(\tau_v)^\vee$; equivalently, $\pi_v^\vee$ contains $\sigma(\tau_v)$.
\end{thm}

Theorem~\ref{thm:main} is the case of trivial inertial types and parallel weight. For crystalline representations of non-parallel weight, hypothesis (4) follows from a condition on the digits of the weights in base $p$. Since $p$ is unramified, the embeddings of $F_v$ in $\overline\Q_p$ correspond to the embeddings of $k_v$ in $\overline\F_p$, and these form a single cycle under the Frobenius. We index them by $j\in\Z/f_v$ so that
\[
\kappa_{j+1}=\kappa_j^{\,p},\qquad\text{that is,}\quad \kappa_{j+1}(x)=\kappa_j(x)^p\ \text{ for }x\in k_v .
\]
The choice of $\kappa_0$ is arbitrary, and the conditions below do not depend on it.

\begin{cor}\label{cor:nonparallel}
Let $p\ge5$ be unramified in $F$ and let $\rho$ satisfy hypotheses \textup{(2)} and \textup{(3)} of Theorem~\ref{thm:general}. Assume that for every $v\mid p$, $\rho|_{G_{F_v}}$ is crystalline with Hodge--Tate weights $h_j<h_j+k_j-1$ at the embedding $j$, where $2\le k_j\le p^2+1$. Write $k_j-2=a_j+b_jp$ with $0\le a_j,b_j\le p-1$, and assume that for every $v$ and every $j\in\Z/f_v$:
\begin{enumerate}[label=\textup{(\roman*)}]
\item $a_j+b_{j-1}\le p-1$;
\item if $b_j\ge1$ and $a_j\le p-2$, then $b_{j-1}\le a_j+1$;
\item $a_j+b_{j-1}<p-1$ for at least one $j\in\Z/f_v$.
\end{enumerate}
Then $\rho$ is modular.
\end{cor}

For parallel weight these conditions give exactly the ranges of Proposition~\ref{prop:range}. The following special case, in which some weights are equal to $2$ and the others are almost unrestricted, is likely to be the most useful in applications.

\begin{cor}\label{cor:partial}
Let $p\ge5$ be unramified in $F$ and let $\rho$ satisfy hypotheses \textup{(2)} and \textup{(3)} of Theorem~\ref{thm:general}. Assume that for every $v\mid p$, $\rho|_{G_{F_v}}$ is crystalline with Hodge--Tate weights $h_j<h_j+k_j-1$ at the embedding $j$, and that for every $j\in\Z/f_v$:
\[
2\le k_j\le p^2,\qquad\text{and}\qquad k_j=2\ \text{ or }\ k_{j+1}=2 .
\]
Then $\rho$ is modular.
\end{cor}

In other words, the weight may be arbitrary, up to $p^2$, at any set of embeddings of $F_v$ no two of which are consecutive, provided it is $2$ at the others. For example, if $F$ is real quadratic and $p$ is inert in $F$, Corollary~\ref{cor:partial} applies to the weights $(2,k)$ for every even $k$ with $2\le k\le p^2$.

\begin{rem}[On the ordering of the embeddings]\label{rem:order}
The order on the embeddings above $v$ is cyclic and canonical: two embeddings are consecutive when one is the $p$-th power of the other. The condition of Corollary~\ref{cor:partial} does not depend on the direction of the cycle. Conditions (i) and (ii) of Corollary~\ref{cor:nonparallel} do, when $f_v\ge3$: the high digit $b_{j-1}$ at the embedding $\kappa_{j-1}$ interacts with the low digit $a_j$ at $\kappa_j=\kappa_{j-1}^{\,p}$. All these conditions are stated for embeddings into $\overline\Q_p$, so they are intrinsic to the $p$-adic representation $\rho$. If the weights are given at the real embeddings of $F$, as for a Hilbert modular form, they have to be transported through a fixed isomorphism between $\mathbf C$ and $\overline\Q_p$; the distribution of the real embeddings among the places above $p$, and their cyclic order, depend on that isomorphism.
\end{rem}

Two further non-parallel examples: the weights with $2\le k_j\le p+1$ for all $j$ and $k_j\le p$ for at least one $j\in\Z/f_v$; and, when $f_v=2$, the weights with $k_0\le p+1$ and $k_1\le p(p+2-k_0)$. Theorem~\ref{thm:general} and Corollaries~\ref{cor:nonparallel} and \ref{cor:partial} are proved in Section~\ref{sec:general}.

\subsection{Context}
The modularity lifting theorems of Kisin \cite{Kis09} and of Barnet-Lamb, Gee, Geraghty and Taylor \cite{BLGGT} use control of the components containing the prescribed local lifts, or a condition such as potential diagonalizability. The proof below obtains this component control from the cycle identity and potential modularity.

Calegari, Emerton and Gee \cite{CEG} study globally realizable components through regular, odd, polarized, weakly irreducible compatible systems. In our proof, potential modularity supplies a pure compatible system; after a quadratic CM extension, irreducibility of its $p$-adic member gives weak irreducibility by \cite[Lemma 1.5.13]{CEG}. Their Theorem 2.1.16 then gives simultaneous automorphy with prescribed splitting. Theorem B of \cite{CEG} relates globally realizable components to potential automorphy under its additional hypotheses, which include $p>2(n+1)$; Corollary 4.2.13 concerns their behavior under finite local extension. These results do not by themselves remove hypothesis (2) throughout the range $p\ge5$ considered here.

\subsection{The idea}
The proof never decides on which component of the crystalline ring $\rho$ lies. It shows that the component of $\rho$ cannot differ from one that is automorphic over $F$, and this is read off in the special fibre.

Fix a global setting: a totally real field, a definite quaternion algebra, a level. Call a component of the product of the weight $k$ crystalline rings \emph{automorphic} if it carries a modular lift of $\rhobar$ of that level. Patching in weight $k$, with the weight filtration of Gee and Kisin, gives an identity of cycles in the special fibre,
\[
\sum_{C\ \mathrm{automorphic}}Z(\overline{C})\;=\;\sum_{\sigma}n_k(\sigma)\,\Cs_\sigma ,
\]
where $\overline{C}$ is the special fibre of $C$, $n_k(\sigma)$ is the multiplicity of the Serre weight $\sigma$ in $W_k$, and $\Cs_\sigma$ is a product of local cycles depending only on the local residual representations. By \cite{CEGS}, for a non-Steinberg weight the local cycle is a sum of distinct irreducible components, and different weights give disjoint sets of components. So when $k$ is multiplicity-free the right-hand side has no multiplicities, and two different automorphic components cannot share an irreducible component of their special fibres.

Hypothesis (2) gives the modularity of $\rho$ over some extension, with no control on the behaviour of $p$ in it. We use it only to place $\rho$ in a compatible system. The potential automorphy theorem for compatible systems, in the form with prescribed splitting of \cite[Theorem 2.1.16]{CEG}, then provides totally real Galois extensions $L/F$ in which the places above $p$ split completely and over which $\rho$, or finitely many such representations simultaneously, are modular. This is possible because that theorem is proved through an auxiliary prime different from $p$, so it imposes no condition at $p$. For such $L$ the local rings over $L$ are those over $F$, and the identity holds over $L$.

First take $L$ where $\rho$ is modular. The component of $\rho$ is then automorphic over $L$, so by the identity over $L$ every irreducible component $\eta$ of its special fibre occurs on the right-hand side. The right-hand side is the same over $F$. So by the identity over $F$, $\eta$ also occurs in the special fibre of some component $C_0$ that is automorphic over $F$. By definition, this means that there is a Hilbert eigenform $f_0$ over $F$ of weight $k$ whose Galois representation lifts $\rhobar$ and has its local points on $C_0$. Thus $f_0$ is congruent to $\rho$ modulo $p$, and in addition the local components of $f_0$ and of $\rho$ have the piece $\eta$ of their special fibres in common; at this stage they are not known to be equal.

Then take $L$ where $\rho$ and $f_0$ are both modular. Their components over $L$ are automorphic and share an irreducible component of the special fibre, so they are equal. Hence the component of $\rho$ over $F$ is $C_0$, and the usual argument gives the modularity of $\rho$. The extensions $L$ are not solvable, and no automorphic form is descended; only the equality of two local components is.

\subsection{Organization}
Section~\ref{sec:local} collects the local deformation rings and the cycles of \cite{CEGS}, and gives a complete description of the Steinberg ring away from $p$. Section~\ref{sec:global} constructs the patching functor in the quaternionic setting of \cite[\S 5]{GK}, in a form that contains weight $k$ and all tame types at once, and proves the cycle identity. Section~\ref{sec:proof} proves Theorem~\ref{thm:main}, and gives a variant with no condition on multiplicities when there is a single eigenform of the given weight and level (Proposition~\ref{prop:unique}; see Proposition~\ref{prop:uniquegeneral} for the general case). Section~\ref{sec:weights} is about multiplicity-free weights. Section~\ref{sec:general} proves the general case, Theorem~\ref{thm:general}, and Corollaries~\ref{cor:nonparallel} and \ref{cor:partial}.

\subsection{Conventions}
$E/\Q_p$ is a finite extension, large enough, with ring of integers $\cO$, uniformizer $\vp$ and residue field $\F$. The cyclotomic character is $\eps$ and $\om$ is the Teichm\"uller lift of its reduction. Its Hodge--Tate weight is $-1$; a Hilbert eigenform of parallel weight $k$ gives weights $0$ and $k-1$ in the convention of \cite{GK}. Our reciprocity map $\Art$ sends uniformizers to arithmetic Frobenius. If $\Art^{\mathrm{geom}}$ is the map used in \cite{GK}, then $\Art(z)=\Art^{\mathrm{geom}}(z)^{-1}$, and $\eps(\Art(z))=N(z)^{-1}$ for a local unit $z$. Unless explicitly stated otherwise, Frobenius elements in the automorphic correspondence are geometric.

We use the Serre weights and coefficient types of \cite[\S\S 2.1--2.2]{GK}. Thus the weight $\bigotimes_j(\det^{t_j}\Sym^{s_j})$ corresponds to crystalline Hodge weights $\{t_j,t_j+s_j+1\}$. The notation in \cite{CEGS} uses the dual convention:
\[
W(\rbar)=\{\xi^\vee:\xi\in W_{\mathrm{CEGS}}(\rbar)\},\qquad
\sigma(\tau)=\sigma_{\mathrm{CEGS}}(\tau)^\vee.
\]
This dictionary is stated in \cite[\S 1.3, A remark on normalisations]{CEGScomponents}. In particular the central character of $\sigma(\tau)$ is $\det\tau\circ\Art=(\det\tau)^{-1}\circ\Art^{\mathrm{geom}}$. The cycle indexed here by $\sigma$ corresponds to the cycle indexed by $\sigma^\vee$ in \cite{CEGS}. Duality preserves multiplicities and Steinberg weights. The cyclic indexing in Section~\ref{sec:weights} is our own; the opposite indexing of embeddings in \cite{CEGS} is not used in its formulas.

Cycles, their products and reductions are those of \cite[\S 2.2]{EG}: for a finitely generated module $M$ over a Noetherian local ring, with support of dimension at most $d$, $Z(M)$ is its $d$-dimensional cycle.

\section{Local deformation rings and cycles}\label{sec:local}

All local rings are taken with fixed determinant, so that their special fibres are closed subschemes of one scheme $X$ attached to the residual representation. In this section $K/\Q_l$ is a finite extension, $\rbar\colon G_K\to\GL_2(\F)$, and $R^\sq$ is its framed deformation ring over $\cO$.

\subsection{Fixed determinants}
For a character $\theta\colon G_K\to\cO^\times$ lifting $\det\rbar$, let $R^{\sq,\theta}$ be the quotient of $R^\sq$ parametrizing lifts of determinant $\theta$.

\begin{lem}\label{lem:twist}
Let $\theta,\theta'$ be two lifts of $\det\rbar$. There is a unique character $\chi$, trivial modulo $\vp$, with $\theta'=\theta\chi^2$. Twisting by $\chi$ is an isomorphism $R^{\sq,\theta}\to R^{\sq,\theta'}$. The rings $R^{\sq,\theta}/\vp$ and $R^{\sq,\theta'}/\vp$ are the same quotient of $R^\sq/\vp$, and the twist induces the identity on it.
\end{lem}
\begin{proof}
The group $1+\vp\cO$ is pro-$p$ and $p$ is odd, so squaring is bijective on characters with values in it. Both quotients modulo $\vp$ parametrize the lifts to $\F$-algebras with determinant $\det\rbar$, and $\chi$ is trivial on such algebras.
\end{proof}

We write $X=X(\rbar)$ for the spectrum of this common special fibre. For a quotient $R$ of some $R^{\sq,\theta}$, we transport $R$ to any other determinant by the twist of Lemma~\ref{lem:twist}; this changes neither the set of irreducible components of its generic fibre nor its special fibre as a subscheme of $X$.

\subsection{Crystalline rings}\label{ss:cris}
Let $l=p$ and $K/\Q_p$ unramified. Let $\theta_k$ be a crystalline lift of $\det\rbar$ with Hodge--Tate weight $k-1$ at every embedding, and $R^k$ the reduced, $\cO$-flat quotient of $R^{\sq,\theta_k}$ whose points in finite extensions of $E$ are the crystalline lifts with Hodge--Tate weights $0$ and $k-1$ \cite{Kis08}. When $R^k\ne0$, its generic fibre is formally smooth and equidimensional of dimension $d=3+[K:\Q_p]$ (\cite[Theorem 3.3.8]{Kis08}; see \cite[Theorem 1.2.2]{Kis10} and \cite[Lemma 4.3.1]{EG}). So a point of the generic fibre lies on exactly one irreducible component. Two choices of $\theta_k$ differ by the square of an unramified character, so the special fibre of $R^k$ in $X$ does not depend on the choice.

For a component $C$ of the generic fibre, $\overline{C}$ is the special fibre of its closure in $\Spec R^k$ and $Z(\overline C)$ its $d$-dimensional cycle on $X$. For an integral closed subscheme $\eta\subset X$ of dimension $d$, $m(C;\eta)$ is the multiplicity of $\eta$ in $Z(\overline C)$. As $\overline C$ is equidimensional of dimension $d$, $\eta$ is an irreducible component of $\overline C$ exactly when $m(C;\eta)>0$.

\subsection{Potentially Barsotti--Tate rings and the cycles $\Cs_\sigma$}\label{ss:BT}
Keep $l=p$. Let $\theta=\psi_2\eps^{-1}$ be a lift of $\det\rbar$ with $\psi_2$ of finite order, prime to $p$ on inertia. For a tame inertial type $\tau$ with $\det\tau=\psi_2|_{I_K}$, let $R^\tau$ be the ring of potentially Barsotti--Tate lifts of type $\tau$ and determinant $\theta$ \cite[5.2.1]{GK}; when nonzero, it has relative dimension $d$.

Let $\sigma$ be a non-Steinberg Serre weight whose central character is compatible with $\det\rbar$. By the dual of \cite[Lemma 5.1]{CEGS}, in the conventions above, there are integers $n_\tau(\sigma)$ with
\begin{equation}\label{eq:ntau}
\sigma=\sum_\tau n_\tau(\sigma)\,\overline{\sigma(\tau)}\ \text{ in the Grothendieck group of }\GL_2(k),\qquad
\Cs_\sigma:=\sum_\tau n_\tau(\sigma)\,Z(R^\tau/\vp),
\end{equation}
the sums being over tame types with $\det\tau=\psi_2|_{I_K}$. One may restrict to these because the Grothendieck group splits according to central characters, and the central character of $\overline{\sigma(\tau)}$ determines the tame character $\det\tau$. For the other non-Steinberg weights put $\Cs_\sigma=0$.

\begin{prop}\label{prop:CEGS}
Let $\sigma,\sigma'$ be non-Steinberg Serre weights.
\begin{enumerate}[label=\textup{(\arabic*)}]
\item $\Cs_\sigma$ does not depend on the integers $n_\tau(\sigma)$; it is effective, and non-zero exactly when $\sigma\in W(\rbar)$.
\item For every tame type $\tau$ as above, $Z(R^\tau/\vp)=\sum_{\sigma\in\mathrm{JH}(\overline{\sigma(\tau)})}\Cs_\sigma$.
\item Every integral closed subscheme of $X$ occurs in $\Cs_\sigma$ with multiplicity $0$ or $1$.
\item If $\sigma\ne\sigma'$, no integral closed subscheme occurs in both $\Cs_\sigma$ and $\Cs_{\sigma'}$.
\end{enumerate}
\end{prop}
\begin{proof}
In \cite{CEGS} the determinant is not fixed. Twisting by the universal unramified character congruent to $1$ gives a closed immersion $\iota\colon\Spec R^{\sq,\theta}[[T]]\to\Spec R^\sq$, and the potentially Barsotti--Tate ring of type $\tau$ without determinant condition is the image of $R^\tau[[T]]$: the determinant of a point of that ring differs from $\theta$ by an unramified character congruent to $1$, which has a unique square root of the same kind (\cite[Lemma 4.3.1]{EG}, \cite[Remark 5.2.2]{GK}). So its cycle modulo $\vp$ is $\iota_*(Z(R^\tau/\vp)\times[\F[[T]]])$. The map $Z\mapsto\iota_*(Z\times[\F[[T]]])$ is injective and sends integral subschemes to integral subschemes. The image of $\Cs_\sigma$ is the cycle $C^{\mathrm{CEGS}}_{\sigma^\vee}$. Indeed, dualizing the Grothendieck group identity in \eqref{eq:ntau} gives
\[
\sigma^\vee=\sum_\tau n_\tau(\sigma)\,
                   \overline{\sigma_{\mathrm{CEGS}}(\tau)}.
\]
Parts (1) and (2) therefore follow from \cite[Theorem 5.2]{CEGS} with index $\sigma^\vee$ and the dictionary above. For (3) and (4), the map on irreducible components from a versal ring to the stack $\mathcal Z^{\mathrm{dd},1}$ in \cite[\S 6]{CEGS} preserves multiplicities. By \cite[Theorem 4.6 and the proof of Theorem 6.2]{CEGS}, the pullback of $\mathcal Z(\sigma^\vee)$ is a sum of formal components with coefficient $1$: the versal morphism is formally smooth, and the completion of a reduced excellent local ring is reduced. The map $\sigma\mapsto\mathcal Z(\sigma^\vee)$ is injective, so these sums have disjoint supports for distinct $\sigma$. A single component of the stack may have several formal components at $\rbar$; the assertion concerns their coefficients and disjointness.
\end{proof}

Tame types never contain a Steinberg weight. On the Emerton--Gee stack, the cycle attached to a Steinberg weight is the sum of two labelled components, one of which is also the cycle of a character weight \cite[Theorem 1.2]{CEGS}. Their formal pullbacks need not each have one component, but can share support with another weight cycle. This is why Steinberg weights are excluded in Definition~\ref{def:mf}.

\begin{defn}\label{def:H}
Assume that $k$ is multiplicity-free for $\rbar$. Then $H(\rbar)$ is the set of integral closed subschemes of $X$ of dimension $d$ that occur in $\Cs_\sigma$ for some $\sigma\in W(\rbar)\cap\mathrm{JH}(W_k)$. By Proposition~\ref{prop:CEGS}, each element of $H(\rbar)$ occurs in $\Cs_\sigma$ for exactly one such $\sigma$, with multiplicity $1$.
\end{defn}

\subsection{The Steinberg ring away from $p$}\label{ss:St}
Let $l\ne p$. Assume that $\rbar$ is trivial and that the residue field of $K$ has order $q\equiv 1\pmod p$. Let $\theta$ be an unramified lift of the trivial character, and put $c=\theta(\Frob)$, with $\Frob$ arithmetic in this subsection. A lift of $\rbar$ over $\cO_{E'}$, $E'/E$ finite, is of \emph{Steinberg type} if inertia acts unipotently and non-trivially. We define $R^{\St}$ as the quotient of $R^{\sq,\theta}$ by the intersection of the kernels of all points of Steinberg type and determinant $\theta$. It is the ring denoted $R^{\sq,\tau,\psi,*}$ in \cite[5.2.6]{GK}, for the trivial type and the components that are not potentially unramified. A quotient with the properties (1)--(3) below is constructed in \cite[Corollary (2.6.7)]{Kis09b}, by means of a similar resolution; we include a direct proof, which also describes the support of its special fibre.

\begin{prop}\label{prop:St}
\begin{enumerate}[label=\textup{(\arabic*)}]
\item $R^{\St}$ is an $\cO$-flat domain of dimension $4$.
\item $R^{\St}[1/p]$ is regular of dimension $3$; in particular a point of its generic fibre lies on no other component of $\Spec R^{\sq,\theta}[1/p]$ of Steinberg type.
\item The points of $R^{\St}$ in finite extensions of $E$ are the lifts of Steinberg type, together with the unramified lifts on which Frobenius has eigenvalues $\beta_0$ and $q\beta_0$, where $\beta_0\in 1+\vp\cO$ is the square root of $c/q$ congruent to $1$.
\item Up to the identification of Lemma~\ref{lem:twist}, the special fibre of $R^{\St}$ does not depend on the unramified character $\theta$.
\end{enumerate}
\end{prop}

\begin{proof}
\emph{Step 1: lifts.} A lift of the trivial representation to a complete local $\cO$-algebra $A$ takes values in $\ker(\GL_2(A)\to\GL_2(\F))$, a pro-$p$ group, so it factors through the maximal pro-$p$ quotient of $G_K$. Since $l\ne p$ and $q\equiv 1\pmod p$, this quotient is topologically generated by an arithmetic Frobenius lift $\varphi$ and a generator $s$ of the pro-$p$ part of tame inertia, with the single relation $\varphi s\varphi^{-1}=s^q$. So lifts of determinant $\theta$ correspond to pairs $(\Phi,\Sigma)$ of matrices congruent to $1$ with
\begin{equation}\label{eq:tame}
\Phi\Sigma=\Sigma^q\Phi,\qquad \det\Phi=c,\qquad\det\Sigma=1 .
\end{equation}

\emph{Step 2: Steinberg points.} Let $(\Phi,\Sigma)$ be a point of Steinberg type over $\cO_{E'}$ and write $\Sigma=1+N$, so $N\neq0$, $N^2=0$ and $\Sigma^q=1+qN$. Then \eqref{eq:tame} gives $\Phi N=qN\Phi$. Let $\ell$ be the saturation of the image of $N$, a direct summand of rank $1$ equal to $\ker N$. From $\Phi N=qN\Phi$ we see that $\Phi$ preserves $\ell$; let it act by $\alpha$ on $\ell$ and by $\beta$ on the quotient. Applying $\Phi N=qN\Phi$ to a vector outside $\ell$ gives $\alpha=q\beta$. Then $c=\alpha\beta=q\beta^2$, and $\beta\equiv1$ because $\Phi\equiv 1$. As $p$ is odd, $\beta=\beta_0$. Put
\[
\delta=(q-1)\beta_0\in\vp\cO,\qquad M=\Phi-\beta_0 .
\]
Then $M$ and $N$ both map $\cO_{E'}^2$ into $\ell$, and on $\ell$ the map $M$ is multiplication by $\delta$ and $N$ is zero.

\emph{Step 3: a resolution.} Let $V=\cO^2$. Let $Y$ be the $\cO$-scheme of triples $(\ell,M,N)$, where $\ell\subset V$ is a line (a point of $\PP^1_{\cO}$) and $M,N\in\mathrm{Hom}(V,\ell)$ satisfy $M|_\ell=\delta$ and $N|_\ell=0$. Over the chart of $\PP^1$ where $\ell$ is spanned by $e=(1,z)^t$, writing $M=e\,(\delta-z\mu,\ \mu)$ and $N=\lambda\,e\,(-z,\ 1)$ identifies $Y$ with the affine space with coordinates $(z,\mu,\lambda)$; the other chart is similar. So $Y$ is a rank $2$ affine bundle over $\PP^1_\cO$: it is smooth over $\cO$ of relative dimension $3$, with geometrically irreducible fibres, and it is integral.

Let $\pi\colon Y\to\A^8_\cO$ send $(\ell,M,N)$ to $(M,N)$. It is proper. Let $T$ be its scheme-theoretic image: a closed integral subscheme of $\A^8_\cO$, flat over $\cO$. Let $0$ be the origin of the special fibre. We claim:
\begin{enumerate}[label=(\alph*)]
\item $\pi$ induces an isomorphism $Y_E\to T_E$;
\item $\pi^{-1}(0)=\PP^1_\F$ as a set;
\item on $T$ we have $N^2=0$, $NM=0$, $MN=\delta N$, $\tr M=\delta$, $\det M=0$.
\end{enumerate}
For (a): over an $E$-algebra, $M=e\otimes\mu$ with $\mu(e)=\delta$ a unit, so $\mu$ is surjective and $\ell$ is the image of $M$. Hence $\pi_E$ is a proper monomorphism, that is, a closed immersion, and the formation of the scheme-theoretic image commutes with the flat base change to $E$. For (b): over $\F$ we have $\delta=0$, and the triples with $M=N=0$ are all the lines $\ell$. For (c): the identities hold on $Y$, where $M=e\otimes\mu$ and $N=e\otimes\lambda$ with $\mu(e)=\delta$, $\lambda(e)=0$, and $\cO_T\subset\pi_*\cO_Y$.

\emph{Step 4: normalization and completion.} Let $\nu\colon\widetilde T\to T$ be the finite normalization. Since $Y$ is normal and $\pi$ is dominant, $\pi$ factors through a proper dominant map $\tilde\pi\colon Y\to\widetilde T$, which is surjective. Hence $\nu^{-1}(0)$ is the image of the connected space $\pi^{-1}(0)=\PP^1_\F$ in a finite discrete space, and is one point. Put $A=\cO_{T,0}$ and let $B$ be its normalization. The ring $B$ is thus a finite local normal domain over $A$. Both rings are excellent. Consequently $B\otimes_A\widehat A$ is the completion of the local ring $B$, and is a normal local domain. Flatness of $A\to\widehat A$ preserves the injection $A\hookrightarrow B$, so $\widehat A$ embeds in this domain and is a domain. It is flat over $\cO$ and has dimension $4$.

\emph{Step 5: regularity.} Since $A$ is excellent, the completion map $A\to\widehat A$ is regular. By Step 3(a), $A[1/p]$ is regular, as it is a localization of the smooth $E$-scheme $T_E\cong Y_E$. Regularity ascends along regular morphisms, so $\widehat A[1/p]$ is regular. Its dimension is $3$, the generic dimension of this flat local ring of dimension $4$ over $\cO$; equivalently, its local completions at closed generic points agree with those of $T_E$. We use here the standard properties of excellent rings and their completions \cite[Tag 07QS]{Stacks}.

\emph{Step 6: $R^{\St}=\widehat{\cO}_{T,0}$.} By (c), putting $\Phi=\beta_0+M$ and $\Sigma=1+N$ we get on $T$
\[
\Phi\Sigma=\beta_0+M+\beta_0N+MN=\beta_0+M+q\beta_0N=(1+qN)(\beta_0+M)=\Sigma^q\Phi,
\]
$\det\Phi=\beta_0^2+\beta_0\delta=q\beta_0^2=c$ and $\det\Sigma=1$. So \eqref{eq:tame} holds and we obtain a surjection $R^{\sq,\theta}\to\widehat\cO_{T,0}$. Its points over $\cO_{E'}$ are the points of $T(\cO_{E'})$ reducing to $0$; by (a) and the properness of $\pi$ these are the images of the points of $Y(\cO_{E'})$. By Step 2 every point of Steinberg type is such a point. Conversely a point of $Y(\cO_{E'})$ with $N\ne0$ is of Steinberg type, and one with $N=0$ is unramified with Frobenius eigenvalues $\beta_0+\delta=q\beta_0$ on $\ell$ and $\beta_0$ on the quotient. Now $\widehat{\cO}_{T,0}[1/p]$ is a Jacobson domain in which $N\ne 0$, so its closed points with $N\neq0$ are dense, and the intersection of the kernels of the points of Steinberg type is zero in $\widehat\cO_{T,0}$. Hence $R^{\St}=\widehat\cO_{T,0}$. This proves (3), and (1) and (2) follow from Steps 4 and 5: two distinct components of Steinberg type through a point would make the local ring non-regular, and by Step 2 every such component lies in $\Spec R^{\St}$.

\emph{Step 7.} Two unramified characters $\theta,\theta'$ lifting the trivial character differ by $\chi^2$ with $\chi$ unramified, and twisting by $\chi$ preserves the Steinberg type. This gives (4).
\end{proof}

We write $\cD=\cD(K)=Z(R^{\St}/\vp)$. By Proposition~\ref{prop:St}(1) it is a non-zero $3$-dimensional cycle on $X(\rbar)$.

\begin{rem}
The ring of all lifts with unipotent inertia has a second component, the unramified one, and the two meet exactly along the unramified points of Proposition~\ref{prop:St}(3). Modulo $\vp$ one has $\delta=0$. The underlying closed set of the special fibre is the formal germ at the origin of the cone of proportional nilpotent pairs $(M,N)$. This follows from the proper surjection $Y\to T$ and the description of $Y_\F$; no assertion about reducedness of the special fibre is needed.
\end{rem}

\subsection{Tuples}\label{ss:tuples}
Let $X_1,\dots,X_n$ be spectra of complete local Noetherian $\F$-algebras with residue field $\F$, and $d_1,\dots,d_n$ integers. A \emph{tuple} is a family $\eta=(\eta_i)$ of integral closed subschemes $\eta_i\subset X_i$ of dimension $d_i$. Its cycle $[\eta]$ is the cycle of the completed tensor product of the rings of the $\eta_i$, on the completed product of the $X_i$. By \cite[Lemma 2.2.14]{EG}, if $Z_i$ is a $d_i$-dimensional cycle on $X_i$ in which $\eta_i$ has multiplicity $a_i(\eta_i)$, then
\begin{equation}\label{eq:expand}
\prod_iZ_i=\sum_\eta\Bigl(\prod_ia_i(\eta_i)\Bigr)[\eta].
\end{equation}

\begin{lem}\label{lem:tuples}
The cycle $[\eta]$ is non-zero. If $\eta\neq\eta'$, then $[\eta]$ and $[\eta']$ have no irreducible component in common. The same holds for the products of $[\eta]$ and $[\eta']$ with a fixed non-zero effective cycle on a further factor. In particular the cycles $[\eta]$ are linearly independent.
\end{lem}
\begin{proof}
The dimension of a completed tensor product over $\F$ is the sum of the dimensions, so $[\eta]$ is non-zero of dimension $\sum d_i$. A common component of $[\eta]$ and $[\eta']$ lies in the completed product of the intersections $\eta_i\cap\eta_i'$. If $\eta_i\neq\eta_i'$ for some $i$, that intersection has dimension less than $d_i$ and the product has dimension less than $\sum d_i$. The same count applies with a further factor.
\end{proof}

\section{Global settings, patching and the cycle identity}\label{sec:global}

\begin{defn}\label{def:setting}
A \emph{global setting} of weight $k$ consists of:
\begin{itemize}
\item a totally real field $F$ in which the prime $p\ge5$ is unramified, and a finite set $\Sigma$ of finite places of $F$ not above $p$, with $[F:\Q]+|\Sigma|$ even;
\item a modular representation $\rbar\colon G_F\to\GL_2(\F)$, absolutely irreducible on $G_{F(\zeta_p)}$, with projective image there different from $A_5$ if $p=5$, and unramified outside $p$ and $\Sigma$;
\item for every $w\in\Sigma$: $\rbar|_{G_{F_w}}$ is trivial and $Nw\equiv1\pmod p$;
\item a finite order character $\psi$ of $G_F$, unramified everywhere, with $\det\rbar=\overline{\psi\eps^{1-k}}$.
\end{itemize}
\end{defn}

Given a setting, put
\[
\theta_k=\psi\eps^{1-k},\qquad\psi_2=\psi\om^{2-k},\qquad\theta=\psi_2\eps^{-1},\qquad\nu=(\eps/\om)^{(k-2)/2},
\]
where $\nu$ is the square root with values in $1+p\Z_p$, so that $\theta=\theta_k\nu^2$. Let $S$ be the union of $\Sigma$ and the set of places above $p$. The local data are the representations $\rbar_v=\rbar|_{G_{F_v}}$ for $v\in S$, the schemes $X_v=X(\rbar_v)$, the dimensions $d_v=3+[F_v:\Q_p]$ for $v\mid p$, and the cycles $\cD_w=\cD(F_w)$ for $w\in\Sigma$. For $v\mid p$ we use the rings $R^k_v$ of \S\ref{ss:cris} and $R_v^{\tau_v}$ of \S\ref{ss:BT}, all transported to the determinant $\theta$ by Lemma~\ref{lem:twist}; thus the points of $R_v^k$ are the lifts $r$ such that $r\otimes\nu^{-1}$ is crystalline of weights $0,k-1$. For $w\in\Sigma$ we use $R_w^{\St}$. Put
\begin{gather*}
R_S=\hotimes_{v\in S}R_v^{\sq,\theta},\\
\Rloc^k=\hotimes_{v\mid p}R_v^k\,\hotimes\,\hotimes_{w\in\Sigma}R_w^{\St},\qquad
\Rloc^\tau=\hotimes_{v\mid p}R_v^{\tau_v}\,\hotimes\,\hotimes_{w\in\Sigma}R_w^{\St},
\end{gather*}
for a family $\tau=(\tau_v)_{v\mid p}$ of tame types with $\det\tau_v=\psi_2|_{I_{F_v}}$. We write $d$ for either $k$ or such a family $\tau$.

\subsection{Modular forms}\label{ss:forms}
Let $D$ be the quaternion algebra over $F$ ramified exactly at $\Sigma$ and at all infinite places. Fix a maximal order, an auxiliary place $v_1$ and the level $U=\prod U_v$ as in \cite[5.3.2]{GK}: $U_v$ is maximal for $v\ne v_1$, and $U_{v_1}$ is the group of matrices that are upper triangular unipotent modulo $v_1$. Then $U$ is sufficiently small. Let $K_p=\prod_{v\mid p}\GL_2(\cO_{F_v})$, with centre $Z_p$, and let $\zeta=\psi_2\circ\Art_F|_{Z_p}$, a character of finite order.

Let $\cC$ be the category of finitely generated $\cO$-modules with a continuous action of $K_p$ on which $Z_p$ acts through $\zeta$, and $\cC^{\mathrm{fin}}$ its subcategory of modules of finite length. For $\vartheta\in\cC$ and a compact open subgroup $V\subset U$ with $V_p=K_p$, let $S(V,\vartheta)$ be the $\cO$-module of functions
\[
f\colon D^\times\backslash(D\otimes_F\A_F^\infty)^\times\to\vartheta,\qquad f(guz)=\psi_2(\Art_F(z))^{-1}u_p^{-1}f(g)\quad(u\in V,\ z\in(\A_F^\infty)^\times).
\]
Since $V$ is sufficiently small, $S(V,\vartheta)\cong\vartheta^{\oplus n(V)}$ where $n(V)$ is the cardinality of $D^\times\backslash(D\otimes\A_F^\infty)^\times/V(\A_F^\infty)^\times$; in particular $S(V,-)$ is exact. Let $\bT$ be the polynomial algebra over $\cO$ in the Hecke operators $T_v,S_v$ for $v\notin S\cup\{v_1\}$, and $\fm$ its maximal ideal attached to $\rbar$. We put $S(\vartheta)=S(U,\vartheta)$.

The objects of $\cC$ that we use are:
\begin{itemize}
\item $L_\tau$, a lattice in $\bigotimes_{v\mid p}\sigma(\tau_v)$, for a family $\tau$ of tame types as above;
\item the Serre weights $\sigma=\bigotimes_v\sigma_v$ whose central character is the reduction of $\zeta$;
\item $L_k=\bigotimes_{v\mid p}\bigotimes_{\iota\colon F_v\to E}\Sym^{k-2}\cO^2$ with the action twisted by the character $\nu\circ\Art_F\circ\det$ of $K_p$. By the conventions of the introduction this is the twist for which $Z_p$ acts through $\zeta$.
\end{itemize}
The reduction of $L_k$ is $\bigotimes_vW_{k,v}$, because the twist is trivial modulo $p$. We write $n_k(\sigma)=\prod_vn_{k,v}(\sigma_v)$ for the multiplicity of $\sigma$ in it, and $M_k=S(L_k)_\fm$.

\begin{lem}\label{lem:twistforms}
\begin{enumerate}[label=\textup{(\arabic*)}]
\item $Z_p$ acts on $L_k$ through $\zeta$, so $L_k$ is an object of $\cC$.
\item Multiplication by $\nu\circ\Art_F\circ\Nrd$ is an isomorphism from $S(L_k)$ onto the space of forms of level $U$, weight $\bigotimes\Sym^{k-2}\cO^2$ with the untwisted action, and central character $\psi\eps^{2-k}$. The Galois representation attached to a Hecke eigensystem in $M_k$ is $\rho_f\otimes\nu$, where $\rho_f$ is the representation of the corresponding eigenform $f$ of parallel weight $k$.
\end{enumerate}
\end{lem}
\begin{proof}
(1) An element $z$ of $\cO_{F_v}^\times$ acts on the tensor product of the $\Sym^{k-2}$ by $N(z)^{k-2}$. On $L_k$ it therefore acts by $N(z)^{k-2}\nu(\Art(z))^2$. Since $\eps(\Art(z))=N(z)^{-1}$, we have
\[
\nu(\Art(z))^2=(\eps/\om)(\Art(z))^{k-2}=N(z)^{2-k}\,\om(\Art(z))^{2-k}.
\]
So $z$ acts by $\om(\Art(z))^{2-k}$, which is $\zeta(z)$ because $\psi$ is unramified.

(2) Let $f\in S(L_k)$ and $f'=(\nu\circ\Art_F\circ\Nrd)f$. For $u\in U$ the idele $\Nrd(u)$ is a unit and $\nu$ is unramified outside $p$, so $\nu(\Art_F\Nrd(u))=\nu(\Art_F\det u_p)$, which cancels the twist in the action of $u_p$ on $L_k$. For $z\in(\A_F^\infty)^\times$ we get the factor $\nu(\Art_F z)^2\psi_2(\Art_F z)^{-1}$, and $\psi_2\nu^{-2}=\psi\om^{2-k}(\eps/\om)^{2-k}=\psi\eps^{2-k}$. For $\gamma\in D^\times$ the reduced norm is totally positive, so $\Art_F$ is trivial on its finite idele and $f'$ is still left invariant. At a place $v$ outside $S\cup\{v_1\}$, with geometric Frobenius $\Frob_v$, multiplication by this character changes the eigenvalues of $T_v$ and $S_v$ by $\nu(\Frob_v)^{-1}$ and $\nu(\Frob_v)^{-2}$, respectively, since $\Art= (\Art^{\mathrm{geom}})^{-1}$. Thus $\rho_{f'}=\rho_{M_k}\otimes\nu^{-1}$, or $\rho_{M_k}=\rho_{f'}\otimes\nu$, as asserted.
\end{proof}

By the Jacquet--Langlands correspondence and local-global compatibility, $\rho_f$ is a lift of $\rbar$ with the following properties:
\begin{itemize}
\item[$(\dagger)$] its determinant is $\theta_k$ and it is unramified outside $S$; it is crystalline with Hodge--Tate weights $0$ and $k-1$ at every place above $p$; inertia acts unipotently and non-trivially at every place of $\Sigma$.
\end{itemize}
For a lift $\rho'$ with the properties $(\dagger)$, $\rho'\otimes\nu$ has determinant $\theta$ and defines a point of $\Rloc^k$.

\begin{lem}\label{lem:JL}
Let $\rho'$ be a lift of $\rbar$ with the properties $(\dagger)$. If $\rho'$ comes from a Hilbert modular eigenform, then $\rho'\otimes\nu$ comes from an eigensystem in $M_k$.
\end{lem}
\begin{proof}
This is the argument of \cite[Lemma 5.3.6]{GK}. Let $\pi$ be the automorphic representation of $\GL_2(\A_F)$ attached to the form. By local-global compatibility away from $p$ (\cite{Car86}, \cite{Tay89}; see \cite[(1)]{Ski09}), $\pi$ is an unramified twist of Steinberg at the places of $\Sigma$ and unramified at the other places not above $p$. So $\pi$ transfers to $D^\times$. At $v\mid p$ the Weil--Deligne representation of $\rho'|_{G_{F_v}}$ corresponds to $\pi_v$ under the local Langlands correspondence (\cite[Theorem 1]{Ski09}, completing \cite{Sai09}). Since $\rho'$ is crystalline, its Weil--Deligne representation is unramified with trivial monodromy, so the generic representation $\pi_v$ is an unramified principal series. The transfer has a non-zero vector of level $U$ and weight $\bigotimes\Sym^{k-2}$.
\end{proof}

\subsection{The patching functor}
Let $q\ge0$ and $g=q-[F:\Q]+|S|-1$. Put
\begin{gather*}
\cT=\cO[[X_{v,i,j}:v\in S,\ 1\le i,j\le2]]/(X_{v_0,1,1}),\\
S_\infty=\cT[[y_1,\dots,y_q]],\qquad R_\infty'=R_S[[x_1,\dots,x_g]],
\end{gather*}
for a fixed $v_0\in S$, and let $\fa\subset S_\infty$ be the ideal generated by the $X_{v,i,j}$ and the $y_i$. For $d=k$ or $\tau$ put $R_\infty^d=\Rloc^d[[x_1,\dots,x_g]]$, a quotient of $R_\infty'$. When $R_\infty^d\ne0$, a count as in \cite[5.4.1]{GK} gives
\begin{equation}\label{eq:dim}
\dim R^d_\infty=1+\sum_{v\mid p}(3+[F_v:\Q_p])+3|\Sigma|+g=4|S|+q=\dim S_\infty .
\end{equation}

\begin{prop}\label{prop:patch}
For a suitable $q$ there are a homomorphism of $\cO$-algebras $S_\infty\to R_\infty'$ and an exact covariant functor $M_\infty$ from $\cC$ to the category of finitely generated $R'_\infty$-modules, with the following properties.
\begin{enumerate}[label=\textup{(\arabic*)}]
\item If $\vartheta$ is free over $\cO$, then $M_\infty(\vartheta)$ is finite free over $S_\infty$. If $\vartheta$ is an $\F$-vector space, then $M_\infty(\vartheta)$ is finite free over $S_\infty/\vp$.
\item There is a natural isomorphism $M_\infty(\vartheta)/\fa\cong S(\vartheta)_\fm$, compatible with a surjection from $R_\infty'/\fa$ to the universal deformation ring of $\rbar$ for deformations of determinant $\theta$ unramified outside $S$.
\item For $d=k$ or $\tau$, the action of $R_\infty'$ on $M_\infty(L_d)$ factors through $R_\infty^d$. The support of $M_\infty(L_d)[1/p]$ is a union of irreducible components of $\Spec R_\infty^d[1/p]$, and $M_\infty(L_d)[1/p]$ is locally free of rank $2$ over it.
\item For $d=\tau$, the support of $M_\infty(L_\tau)[1/p]$ is all of $\Spec R_\infty^\tau[1/p]$.
\end{enumerate}
\end{prop}

We write $M_\infty^d=M_\infty(L_d)$ and $M_\infty^\sigma=M_\infty(\sigma)$. By exactness, a Jordan--H\"older filtration of $L_d/\vp$ induces a filtration of $M_\infty^d/\vp$ whose graded pieces are the $M_\infty^\sigma$; these are modules over the ring of $X_S[[x_1,\dots,x_g]]$, where $X_S$ is the completed product of the $X_v$, $v\in S$, and they do not depend on $d$.

The construction is that of \cite[(2.2.5)--(2.2.9)]{Kis09}, \cite[\S 5.4]{GK} and \cite[\S 5.5]{EG}; the weight and type filtrations, with graded pieces depending only on the Serre weight, are also described in \cite[3.2.3]{Kis10} under its additional assumption that the local residual representation is absolutely irreducible. Here we construct the functor from the framed finite level inputs below, allowing locally reducible residual representations and several places above $p$. In \cite{GK} it is carried out for the lattices $L_\tau$, and the independence of the graded pieces is obtained by a finiteness argument. We need it for $L_k$ and the $L_\tau$ at once. Two points make this possible: the twist by $\nu$ built into $L_k$ puts all the objects in one deformation problem, with determinant $\theta$; and patching the functor $\vartheta\mapsto S(\vartheta)_\fm$ on $\cC^{\mathrm{fin}}$, rather than individual modules, makes the independence automatic. We give the argument, isolating the facts at finite level that it uses.

\begin{proof}
\emph{Finite level.} A \emph{Taylor--Wiles set} of level $N$ is a set $Q$ of $q$ places of $F$, disjoint from $S\cup\{v_1\}$, such that $Nv\equiv1\pmod{p^N}$ and $\rbar(\Frob_v)$ has distinct eigenvalues for $v\in Q$. Let $\Delta_Q$ be the maximal $p$-power quotient of $\prod_{v\in Q}k_v^\times$, and $U_Q\subset U_0(Q)\subset U$ the usual subgroups, with $U_0(Q)/U_Q\cong\Delta_Q$. Let $R_Q^\sq$ be the universal ring for $S$-framed deformations of $\rbar$ of determinant $\theta$ unramified outside $S\cup Q$, and $R_Q$ the unframed one, so that $R_Q^\sq\cong R_Q\hotimes_\cO\cT$. For $\vartheta\in\cC$ let $M_Q(\vartheta)=S(U_Q,\vartheta)_{\fm_Q}$, where $\fm_Q$ is the maximal ideal of the Hecke algebra generated by $\fm$ and by a choice of eigenvalue of $U_{\vp_v}$ for $v\in Q$. We use the following facts.
\begin{enumerate}[label=(F\arabic*)]
\item Let $q=\dim_\F H^1(G_{F,S\cup\{v_1\}},\mathrm{ad}^0\rbar(1))$. For every $N\ge1$ there is a Taylor--Wiles set $Q_N$ of level $N$ such that $R_{Q_N}^\sq$ is a quotient of $R_\infty'$ as an $R_S$-algebra \cite[Proposition (2.2.4)]{Kis09}.
\item $M_Q$ is an exact functor from $\cC$ to modules over $\cO[\Delta_Q]$ and $R_Q$. The action of $\Delta_Q$ is the one induced by the map $\cO[\Delta_Q]\to R_Q$ given by the restriction to inertia at $Q$ of the universal deformation.
\item There is a natural isomorphism between the $\Delta_Q$-coinvariants of $M_Q(\vartheta)$ and $S(\vartheta)_\fm$, compatible with $R_Q\to R_\emptyset$. As an $\cO[\Delta_Q]$-module, $M_Q(\vartheta)$ is a direct summand of $\vartheta\otimes_\cO\cO[\Delta_Q]^{r}$ for some $r$.
\item For $d=k$ or $\tau$, the action of $R_S$ on $M_Q(L_d)\otimes_{R_Q}R_Q^\sq$ factors through $\Rloc^d$.
\end{enumerate}
The spaces $S(V,\vartheta)$ are those of \cite[(2.1.1)]{Kis09}, which allows any continuous representation on a finite free module over a topological $\Z_p$-algebra and any continuous central character; the hypotheses (1)--(4) of \cite[(2.2)]{Kis09} hold in a global setting, Kisin's condition at $p=5$ follows from $[F(\zeta_5):F]=4$. The separate exclusion of projective image $A_5$ on $G_{F(\zeta_5)}$, imposed in the global setting, is retained for the use of \cite[\S 5.2.4 and Lemma 5.3.6]{GK} in property (4). When $\vartheta$ is a lattice, (F2) is \cite[(2.2.5)]{Kis09} and (F3) is \cite[Lemmas (2.1.4) and (2.1.7)]{Kis09}; the latter applies because $Nv\equiv1\pmod p$ and the eigenvalues of $\rbar(\Frob_v)$ are distinct for $v\in Q$. In general: $S(U_Q,\vartheta)\cong\vartheta^{\oplus n(U_Q)}$ and $\Delta_Q$ acts freely on the double coset space, by the proof of \cite[Lemma (2.1.4)]{Kis09}, which gives the exactness and the last assertion of (F3) for all $\vartheta$. An object of $\cC^{\mathrm{fin}}$ is a quotient of a finite direct sum of lattices of the form $\cO[K_p/K']\otimes_{\cO[Z_p/Z'],\zeta}\cO$, for an open normal subgroup $K'$ with $Z'=K'\cap Z_p$ on which $\zeta$ is trivial. Its kernel is a lattice. So the Galois representation, the action of $R_Q$ and the isomorphism of (F3) extend from such lattices to $\cC^{\mathrm{fin}}$ by exactness and the five lemma, and they are natural because $R_Q$ is topologically generated by the traces of Frobenius elements, which act through Hecke operators. They extend to $\cC$ by passage to the limit over $\vartheta/\vp^n$. Fact (F4) is the statement made in \cite[(2.2.10)]{Kis09} for the same modules at Taylor--Wiles level: it follows from the compatibility of the Galois representations of Hilbert eigenforms with the local Langlands correspondence at $p$ and away from $p$, and of the local and global Jacquet--Langlands correspondences, with the references given in the proof of Lemma~\ref{lem:JL}; see also \cite[3.2.3]{Kis10} and \cite[\S 4]{Kis08}. In detail: the Hecke algebra of $M_Q(L_d)$ is reduced and $\cO$-flat, and its points are eigenforms of weight $L_d$ and level $U_Q$. Their Galois representations are potentially Barsotti--Tate of type $\tau_v$, or $\nu$-twists of crystalline representations of weights $0,k-1$, at $v\mid p$, and of Steinberg type at $w\in\Sigma$ because $D$ ramifies there. Since $R_v^{\tau_v}$, $R_v^k$ and $R_w^{\St}$ are the reduced $\cO$-flat quotients cut out by these conditions on points, the action factors through $\Rloc^d$.

\emph{Choices.} For each $N$ fix $Q_N$ as in (F1), a surjection $\Z_p^q\to\Delta_{Q_N}$, and a surjection $R_\infty'\to R_{Q_N}^\sq$ of $R_S$-algebras. The first gives $S_\infty\to\cT[\Delta_{Q_N}]$, whose kernel $\fb_N$ is contained in the ideal generated by the $(1+y_i)^{p^N}-1$. By (F2), $R_{Q_N}^\sq$ is an $S_\infty$-algebra, and we lift this to a homomorphism $\phi_N\colon S_\infty\to R_\infty'$. For $\vartheta\in\cC^{\mathrm{fin}}$ put
\[
M_N^\sq(\vartheta)=M_{Q_N}(\vartheta)\otimes_{R_{Q_N}}R^\sq_{Q_N}\;\cong\;M_{Q_N}(\vartheta)\hotimes_\cO\cT ,
\]
an exact functor to modules over $R_\infty'$, on which $S_\infty$ acts through $\phi_N$. By (F3),
\begin{equation}\label{eq:finlevel}
M_N^\sq(\vartheta)/\fa\cong S(\vartheta)_\fm,\qquad M_N^\sq(\vartheta)\text{ is a direct summand of }\vartheta\otimes_\cO(S_\infty/\fb_N)^{r}.
\end{equation}

\emph{Ultraproducts.} Fix a non-principal ultrafilter $\fU$ on the set of positive integers. For a family $(A_N)$ of finite sets of bounded cardinality, the ultraproduct $\prod_{\fU}A_N$ is the quotient of $\prod_NA_N$ identifying two families that agree on a set in $\fU$. It is finite, it is isomorphic to $A_N$ for a set of $N$ in $\fU$, with any finite amount of extra structure, and the formation of ultraproducts is an exact functor. Let $\fa'$ run over the open ideals of $S_\infty$. By \eqref{eq:finlevel} and Nakayama's lemma, $M_N^\sq(\vartheta)/\fa'$ is generated over $S_\infty/\fa'$ by a number of elements bounded by the length of $S(\vartheta)_\fm$, so its cardinality is bounded independently of $N$. Define
\[
M_\infty(\vartheta)=\varprojlim_{\fa'}\ \prod_{\fU}M_N^\sq(\vartheta)/\fa'\qquad(\vartheta\in\cC^{\mathrm{fin}}).
\]
Each term is a finite $S_\infty/\fa'$-module, functorial in $\vartheta$. To prove exactness we use a cofinal family of ideals for which the finite level quotient is exact. Write $S_\infty=\cO[[z_1,\ldots,z_a]]$, using all its framing and diamond variables, and put
\[
I_{t,m}=(\vp^t,z_1^m,\ldots,z_a^m).
\]
Fix an exact sequence in $\cC^{\mathrm{fin}}$ and choose $t_0$ such that $\vp^{t_0}$ annihilates its three terms. Use all $t\ge t_0$ and $m\ge1$. For each fixed pair $t,m$ and all sufficiently large $N$, we have $\fb_N\subset I_{t,m}$. The free action of $\Delta_{Q_N}$ on the double cosets gives, before Hecke localization and naturally in $\vartheta$, a direct sum of modules $\vartheta\otimes_\cO\cO[\Delta_{Q_N}]$. After adjoining the framing variables and reducing modulo $I_{t,m}$ these become copies of $\vartheta\otimes_\cO S_\infty/I_{t,m}$. The latter quotient is free over $\cO/\vp^t$, so this operation is exact on the chosen sequence. Hecke localization preserves exactness and commutes with these quotients. Thus the sequences modulo $I_{t,m}$ are exact for all sufficiently large $N$. Their ultraproducts are exact, and inverse limits of these finite modules are exact. Cofinality of the $I_{t,m}$ proves that $M_\infty$ is exact on $\cC^{\mathrm{fin}}$. For $\vartheta\in\cC$ put $M_\infty(\vartheta)=\varprojlim_n M_\infty(\vartheta/\vp^n)$; the Artin--Rees lemma and the same exactness of finite inverse limits give exactness on $\cC$.

\emph{The actions.} The maximal ideal of $R_\infty'$ acts nilpotently on the finite module $M_N^\sq(\vartheta)/\fa'$, with an exponent $e$ bounded in terms of its cardinality, hence independently of $N$. So $R_\infty'$ acts on the ultraproduct through $R_\infty'/\fm^e$, and on $M_\infty(\vartheta)$ by continuity, functorially in $\vartheta$. For each $e$ there are finitely many homomorphisms $S_\infty\to R_\infty'/\fm^e$, so the reduction of $\phi_N$ is the same for a set of $N$ in $\fU$. These reductions are compatible and define $\phi\colon S_\infty\to R_\infty'$, through which $S_\infty$ acts on $M_\infty(\vartheta)$.

\emph{Property (2).} The first isomorphism of \eqref{eq:finlevel} is natural and compatible with $R_\infty'\to R_{Q_N}^\sq\to R_\emptyset$, and for $\fa'\supset\fa$ the modules $M_N^\sq(\vartheta)/\fa'$ do not depend on $N$. Passing to ultraproducts and to the limit gives (2).

\emph{Property (1).} Let $\vartheta$ be free of rank $t$ over $\cO/\vp^n$. By \eqref{eq:finlevel}, $M_N^\sq(\vartheta)$ is projective, hence free, over the local ring $S_\infty/(\vp^n,\fb_N)$, of a rank $r_0$ which by (2) is the rank of $S(\vartheta)_\fm$ over $\cO/\vp^n$, independent of $N$. Given $\fa'$, we have $\fb_N\subset\fa'$ for $N$ large, so $M_N^\sq(\vartheta)/\fa'$ is free of rank $r_0$ over $S_\infty/(\fa',\vp^n)$ for almost all $N$. Hence the ultraproduct is free of rank $r_0$ over $S_\infty/(\fa',\vp^n)$ and $M_\infty(\vartheta)$ is free of rank $r_0$ over $S_\infty/\vp^n$. The case of a lattice follows by passing to the limit over $n$.

\emph{Property (3).} By (F4) and exactness, $R_\infty'$ acts on $M_N^\sq(L_d/\vp^n)=M_N^\sq(L_d)/\vp^n$ through $R_\infty^d$, for all $N$ and $n$; hence also on $M_\infty(L_d)$. If $R_\infty^d=0$ or $M_\infty(L_d)=0$, the support statement is empty. Otherwise, by (1), $M_\infty(L_d)$ is a nonzero free module over $S_\infty$, whose action factors through $R_\infty^d$. So its depth as an $R_\infty^d$-module is at least $\dim S_\infty=\dim R_\infty^d$, by \eqref{eq:dim}. The ring $R_\infty^d[1/p]$ is regular, by \S\ref{ss:cris}, Proposition~\ref{prop:St}(2) and the formal smoothness of the generic fibres of the potentially Barsotti--Tate rings: a completed tensor product over $\cO$ of rings with formally smooth generic fibres again has a formally smooth generic fibre (compare the proof of \cite[Lemma 3.2.9]{Kis10}). By the Auslander--Buchsbaum formula $M_\infty(L_d)[1/p]$ is projective over $R_\infty^d[1/p]$, so its support is a union of irreducible components. The quotient of $R_\infty^d$ by the annihilator of $M_\infty(L_d)$ embeds in $\operatorname{End}_{S_\infty}(M_\infty(L_d))$, so it is finite over $S_\infty$. Each generic component of the support has the full dimension and therefore dominates $\Spec S_\infty[1/p]$: the kernel in this domain has height zero. The finite map is surjective, so the component contains a point above $\fa$. By (2) this is a point of the support of $S(L_d)_\fm$, hence an eigenform. Near this point the module is free of positive rank over the supported component. Its quotient by $\fa$ is therefore faithful over the corresponding quotient ring. Since this action factors through the Hecke algebra on $S(L_d)_\fm$, the deformation quotient agrees there with that Hecke algebra, as in \cite[Lemma 5.4.3]{GK}. Thus the local rank is the multiplicity of the eigensystem in $S(L_d)_\fm\otimes\overline\Q_p$. This is $2$: the corresponding automorphic representation of $D^\times$ has multiplicity one, its local components contribute a line at every place different from $v_1$, and a plane at $v_1$, where it is an unramified principal series and $U_{v_1}$ is a pro-$l$ Iwahori subgroup; see \cite[5.3.4]{GK}.

\emph{Property (4).} By \cite[Lemma 5.3.6]{GK}, every irreducible component of $\Spec\Rloc^\tau[1/p]$ contains the local point of an eigenform in $S(L_\tau)_\fm$. That lemma rests on \cite[Lemma 5.2.5]{GK}, the existence of modular lifts on every component of the potentially Barsotti--Tate rings; this is the only place where an input of this kind is used. This point lies in the support of $M_\infty(L_\tau)$ by (2), and it lies on a single component of $\Spec R_\infty^\tau[1/p]$ by regularity. So every component is in the support.
\end{proof}

\subsection{Automorphic components}
\begin{defn}
A family $C=(C_v)_{v\mid p}$, with $C_v$ an irreducible component of the generic fibre of $R_v^k$, is an \emph{automorphic component} of the setting if $M_\infty^k[1/p]$ is supported on the corresponding component of $\Spec R_\infty^k[1/p]$. We write $\cA$ for the set of automorphic components.
\end{defn}
After enlarging $E$, the quotients of the rings $R_v^k$ by their minimal primes are geometrically integral, and so is $R_w^{\St}$, whose construction in Proposition~\ref{prop:St} commutes with extension of $\cO$. By \cite[Lemma 3.3(5)]{BLGHT} the irreducible components of $\Spec R_\infty^k[1/p]$ are then indexed by such families.

\begin{lem}\label{lem:aut}
\begin{enumerate}[label=\textup{(\arabic*)}]
\item A family $C$ is in $\cA$ if and only if there is an eigenform $f$ contributing to $M_k$ such that for every $v\mid p$ the local point of $\rho_f$ lies on $C_v$.
\item Let $\rho'$ be a lift of $\rbar$ with the properties $(\dagger)$. If the family of the components of its local points above $p$ is in $\cA$, then $\rho'$ comes from an eigenform contributing to $M_k$; in particular it is modular.
\end{enumerate}
\end{lem}
\begin{proof}
A lift $\rho'$ with the properties $(\dagger)$ gives, through $\rho'\otimes\nu$, a point $x$ of $\Spec R_\infty^k[1/p]$ that contains $\fa$. By regularity it lies on exactly one irreducible component, the one indexed by the components of its local points. If that family is in $\cA$, the fibre of $M_\infty^k$ at $x$ is non-zero by Proposition~\ref{prop:patch}(3). Since $x$ contains $\fa$, the fibre of $M_k$ at $x$ is non-zero by Proposition~\ref{prop:patch}(2), so $\rho'$ comes from an eigenform. This proves (2). If conversely $\rho'=\rho_f$, then $x$ is in the support of $M_\infty^k$, and so is the unique component through it. Finally, if $C\in\cA$, its component of $\Spec R_\infty^k[1/p]$ contains a point above $\fa$ in the support of $M_k$, as in the proof of Proposition~\ref{prop:patch}(3).
\end{proof}

\begin{lem}\label{lem:cycles}
Let $\cD_\Sigma$ be the product of the cycles $\cD_w$ for $w\in\Sigma$ with the cycle of the power series ring $\F[[x_1,\dots,x_g]]$.
\begin{enumerate}[label=\textup{(\arabic*)}]
\item $\displaystyle Z(M_\infty^k/\vp)=2\sum_{C\in\cA}\ \prod_{v\mid p}Z(\overline C_v)\times\cD_\Sigma=\sum_\sigma n_k(\sigma)\,Z(M_\infty^\sigma)$.
\item $M_\infty^\sigma\ne0$ if and only if $\sigma_v\in W(\rbar_v)$ for every $v\mid p$.
\item If $\sigma_v$ is non-Steinberg for every $v\mid p$, then $\displaystyle Z(M_\infty^\sigma)=2\prod_{v\mid p}\Cs_{\sigma_v}\times\cD_\Sigma$.
\end{enumerate}
\end{lem}
\begin{proof}
(1) Let $C\in\cA$ and let $P_v\subset R_v^k$ be the minimal prime of $C_v$. By \cite[Lemma 3.3]{BLGHT}, the ideal $P_C$ of $R_\infty^k$ generated by the $P_v$ is a minimal prime, every minimal prime is of this form, and
\[
R_\infty^k/P_C=\hotimes_{v\mid p} R_v^k/P_v\ \hotimes\ \hotimes_{w\in\Sigma} R_w^{\St}\ \hotimes\ \cO[[x_1,\dots,x_g]]
\]
is an $\cO$-flat domain. Since $M_\infty^k$ is $\vp$-torsion free and $M_\infty^k[1/p]$ is locally free of rank $2$ on its support, \cite[Proposition 2.2.13]{EG} gives $Z(M_\infty^k/\vp)=2\sum_{C\in\cA}Z\bigl((R_\infty^k/P_C)/\vp\bigr)$, and $Z\bigl((R_\infty^k/P_C)/\vp\bigr)=\prod_vZ(\overline C_v)\times\cD_\Sigma$ by \cite[Lemma 2.2.14]{EG}. This is the first equality. The second is the additivity of cycles \cite[Lemma 2.2.7]{EG} applied to the filtration by the $M_\infty^\sigma$.

(2) By Proposition~\ref{prop:patch}(1),(2), $M_\infty^\sigma$ is free over $S_\infty/\vp$ with $M_\infty^\sigma/\fa=S(\sigma)_\fm$, so it is non-zero exactly when $S(\sigma)_\fm$ is. Apply \cite[Corollary 5.4.5]{GK}.

(3) Let $\tau$ be a family of tame types with $\det\tau_v=\psi_2|_{I_{F_v}}$. By Proposition~\ref{prop:patch}(3),(4), $M_\infty^\tau[1/p]$ is locally free of rank $2$ over all of $\Spec R_\infty^\tau[1/p]$. Since $R_\infty^\tau$ is $\cO$-flat, \cite[Proposition 2.2.13]{EG}, applied to $M_\infty^\tau$ and to $R_\infty^\tau$, gives $Z(M_\infty^\tau/\vp)=2\,Z(R_\infty^\tau/\vp)$. With \cite[Lemma 2.2.14]{EG} and the filtration by the $M_\infty^{\sigma'}$ this reads
\begin{equation}\label{eq:tauid}
\prod_{v\mid p}Z(R_v^{\tau_v}/\vp)\times\cD_\Sigma=\tfrac12\sum_{\sigma'}\ \prod_{v\mid p}m_{\sigma'_v}(\tau_v)\,Z(M_\infty^{\sigma'}),
\end{equation}
where $m_{\sigma'_v}(\tau_v)\in\{0,1\}$ is the multiplicity of $\sigma'_v$ in $\overline{\sigma(\tau_v)}$. If some $R_v^{\tau_v}$ is zero the identity still holds: then $S(L_\tau)_\fm=0$, so by exactness $S(\sigma')_\fm=0$ for every $\sigma'$ in the sum. Multiply \eqref{eq:tauid} by $\prod_vn_{\tau_v}(\sigma_v)$, with the integers of \eqref{eq:ntau}, and sum over all families $\tau$. The left side becomes $\prod_v\Cs_{\sigma_v}\times\cD_\Sigma$ by the definition of $\Cs_\sigma$. On the right, the coefficient of $Z(M_\infty^{\sigma'})$ becomes $\tfrac12\prod_v\sum_{\tau_v}n_{\tau_v}(\sigma_v)m_{\sigma'_v}(\tau_v)$, and each inner sum is $1$ if $\sigma'_v=\sigma_v$ and $0$ otherwise, because \eqref{eq:ntau} expresses $\sigma_v$ in the Grothendieck group. This is the computation of \cite[(5.2.3)]{CEGS}.
\end{proof}

\begin{prop}\label{prop:tuple}
Assume that $k$ is multiplicity-free for $\rbar_v$ at every $v\mid p$. Let $\eta=(\eta_v)_{v\mid p}$ be a tuple, $\eta_v\subset X_v$ being integral of dimension $d_v$. Then
\[
\sum_{C\in\cA}\ \prod_{v\mid p}m(C_v;\eta_v)=\begin{cases}1&\text{if }\eta_v\in H(\rbar_v)\text{ for every }v,\\0&\text{otherwise.}\end{cases}
\]
\end{prop}
\begin{proof}
In the second sum of Lemma~\ref{lem:cycles}(1) only the weights with $M_\infty^\sigma\ne0$ contribute. By Lemma~\ref{lem:cycles}(2) these are the $\sigma$ with $\sigma_v\in W(\rbar_v)\cap\mathrm{JH}(W_{k,v})$ for all $v$; by hypothesis they have $n_k(\sigma)=1$ and are non-Steinberg at every $v$, so Lemma~\ref{lem:cycles}(3) applies. Hence
\[
\sum_{C\in\cA}\ \prod_{v\mid p}Z(\overline C_v)\times\cD_\Sigma=\sum_{\sigma}\ \prod_{v\mid p}\Cs_{\sigma_v}\times\cD_\Sigma ,
\]
the sum on the right being over these $\sigma$. They are exactly the families $(\sigma_v)_v$ with $\sigma_v\in W(\rbar_v)\cap\mathrm{JH}(W_{k,v})$ for every $v$, so the right side is $\prod_v\bigl(\sum_{\sigma_v}\Cs_{\sigma_v}\bigr)\times\cD_\Sigma$. Expand both sides by \eqref{eq:expand}; the sums are finite. On the left the coefficient of $[\eta]\times\cD_\Sigma$ is the left side of the statement. On the right it is the product over $v$ of the number of $\sigma_v\in W(\rbar_v)\cap\mathrm{JH}(W_{k,v})$ such that $\eta_v$ occurs in $\Cs_{\sigma_v}$, counted with multiplicity. By Definition~\ref{def:H} this number is $1$ if $\eta_v\in H(\rbar_v)$ and $0$ otherwise. The cycles $[\eta]\times\cD_\Sigma$ are linearly independent by Lemma~\ref{lem:tuples}, so the coefficients agree.
\end{proof}

\begin{cor}\label{cor:unique}
Under the assumption of Proposition~\ref{prop:tuple}:
\begin{enumerate}[label=\textup{(\arabic*)}]
\item if $\eta_v\in H(\rbar_v)$ for every $v$, there is exactly one $C\in\cA$ such that $\eta_v$ is an irreducible component of $\overline C_v$ for every $v$, and then $m(C_v;\eta_v)=1$ for every $v$;
\item if $C\in\cA$ and $\eta_v$ is an irreducible component of $\overline C_v$ for every $v$, then $\eta_v\in H(\rbar_v)$ for every $v$.
\end{enumerate}
\end{cor}
\begin{proof}
$\eta_v$ is an irreducible component of $\overline C_v$ exactly when $m(C_v;\eta_v)>0$, and the left side of Proposition~\ref{prop:tuple} is a sum of non-negative integers.
\end{proof}

\section{Proof of Theorem \ref{thm:main}}\label{sec:proof}

Let $\rho$ and $\rhobar$ be as in Theorem~\ref{thm:main}.

\subsection{Reduction to a global setting}\label{ss:red}
Let $u\nmid p$ be a finite place of $F$. By Grothendieck's monodromy theorem, after a finite extension of $F_u$ the inertia group acts on $\rho$ either trivially, or unipotently and non-trivially. Choose a solvable totally real Galois extension $F_1/F$ such that:
\begin{itemize}
\item every place of $F$ above $p$ splits completely in $F_1$;
\item $F_1$ is linearly disjoint over $F$ from $\overline F^{\ker\rhobar}(\zeta_p)$;
\item at every place of $F_1$ not above $p$, inertia acts on $\rho$ trivially, or unipotently and non-trivially; let $\Sigma$ be the set of places of the second kind;
\item for every $w\in\Sigma$, $\rhobar|_{G_{F_{1,w}}}$ is trivial and $Nw\equiv1\pmod p$;
\item $[F_1:\Q]+|\Sigma|$ is even.
\end{itemize}
Such a field exists by \cite[Lemma 4.1.2]{CHT}, which gives a soluble Galois extension, linearly disjoint from a given field, with prescribed local extensions at finitely many places; the infinite places are included, with trivial local extension, to keep the field totally real. For the parity one takes a further totally real quadratic extension, still disjoint from the avoidance field, in which the places above $p$ and the places of $\Sigma$ split; such a choice follows from \cite[Lemma A.2.2]{BLGGT}.

Over $F_1$, hypotheses (1)--(4) hold with the same local fields and the same local representations above $p$, and $\rhobar$ is modular by solvable base change. Write $\det\rho=\psi\eps^{1-k}$. The character $\psi$ has finite order because $\rho$ is crystalline with weights $0$ and $k-1$ above $p$, and over $F_1$ it is unramified everywhere. So $(F_1,\Sigma,\rhobar,\psi)$ is a global setting of weight $k$, and $\rho|_{G_{F_1}}$ has the properties $(\dagger)$. If it is modular then so is $\rho$, by solvable descent \cite[Lemma 2.2.2]{BLGGT}: the pair $(\rho,\det\rho)$ is a totally odd polarized representation in the sense of \cite[\S 2.1]{BLGGT}, and $\rho|_{G_{F_1}}$ is irreducible. From now on $F=F_1$ and $\rbar=\rhobar$.

\subsection{Extensions where given lifts are modular}
\begin{lem}\label{lem:L}
Fix a global setting of weight $k$ over $F$. Let $\rho_1,\dots,\rho_n$, $n\ge1$, be potentially modular lifts of $\rbar$ with the properties $(\dagger)$. There is a totally real Galois extension $L/F$ such that:
\begin{enumerate}[label=\textup{(\arabic*)}]
\item every place of $F$ above $p$ or in $\Sigma$ splits completely in $L$;
\item $L$ is linearly disjoint over $F$ from $\overline F^{\ker\rbar}(\zeta_p)$;
\item every $\rho_i|_{G_L}$ is modular.
\end{enumerate}
For such $L$, let $\Sigma_L$ be the set of places of $L$ above $\Sigma$. Then $(L,\Sigma_L,\rbar|_{G_L},\psi|_{G_L})$ is a global setting of weight $k$, whose local data at a place above $v\in S$ are those of $F$ at $v$, and every $\rho_i|_{G_L}$ comes from an eigenform contributing to the module $M_k$ of that setting.
\end{lem}
\begin{proof}
By potential modularity and the Brauer argument of \cite{Die04}, each $\rho_i$ belongs to a regular, odd compatible system over $F$. We recall the part of this argument that uses dimension two. Choose a finite Galois totally real extension $F'/F$ over which $\rho_i$ is cuspidal Hilbert modular. Brauer induction expresses the trivial character of $\operatorname{Gal}(F'/F)$ as an integral combination of characters induced from characters of solvable subgroups. Solvable descent \cite[Lemma 2.2.2]{BLGGT} gives Hilbert modular compatible systems over the corresponding intermediate fields. Forming the same virtual sum of their inductions at every coefficient prime gives a compatible virtual representation. The restrictions and conjugacies entering the Mackey formula agree at all coefficient primes by compatibility and Chebotarev, since they agree at $p$. Every member of a cuspidal Hilbert modular compatible system is irreducible; the resulting character norm is therefore $1$, as at $p$. Since the virtual representation has dimension $2$, it is an actual irreducible representation. This is the descent argument in \cite[\S 3.2]{Die07} and \cite{Die04}; compare the proof of \cite[Theorem 5.5.1]{BLGGT}. Purity follows after restriction to $F'$ and descends, since a power of each Frobenius eigenvalue is a Frobenius eigenvalue over $F'$. Choose an imaginary quadratic field $M$ linearly disjoint from $\overline F^{\ker\rbar}(\zeta_p)$ and put $E_0=FM$. Let $c$ be a complex conjugation and $B$ the alternating form on the space of $\rho_i$, so that $B(\rho_i(g)x,\rho_i(g)y)=\det\rho_i(g)B(x,y)$. The pairing $\langle x,y\rangle=B(x,\rho_i(c)y)$ satisfies $\langle\rho_i(\delta)x,\rho_i(c\delta c^{-1})y\rangle=\det\rho_i(\delta)\langle x,y\rangle$ for $\delta\in G_{E_0}$ and $\langle x,y\rangle=-\det\rho_i(c)\langle y,x\rangle$. So $(\rho_i|_{G_{E_0}},\det\rho_i)$ is a polarized pair in the sense of \cite[1.5.1]{CEG}, and it is odd because $\det\rho_i(c)=-1$. The determinant characters form a compatible system, and the same alternating pairing gives an odd polarization at every coefficient prime. The systems restricted to $E_0$ are pure and regular. By \cite[Lemma 1.5.13]{CEG}, each is a direct sum of weakly irreducible compatible systems. Its $p$-adic member is irreducible, since $M$ was chosen disjoint from the residual field. Hence the sum has one term, and each system over $E_0$ is weakly irreducible.

Apply \cite[Theorem 2.1.16]{CEG} over the CM field $E_0$, with $S$ the set of places of $F$ above $p$ or in $\Sigma$, and avoiding $\overline F^{\ker\rbar}(\zeta_p)M$. It gives a Galois extension of CM fields $L'/E_0$, of the form $L'=LE_0$ with $L/F$ totally real and Galois, in which the places of $S$ split completely in $L$, linearly disjoint from the field to avoid, and such that every $\rho_i|_{G_{L'}}$ is automorphic. This is (1). For (2): the intersection of $L$ with $\overline F^{\ker\rbar}(\zeta_p)$ lies in $L'\cap\overline F^{\ker\rbar}(\zeta_p)M=E_0$, hence in $L\cap E_0=F$, and $\overline F^{\ker\rbar}(\zeta_p)/F$ is Galois. For (3): avoidance preserves the residual image on $G_{L'}$, so $\rho_i|_{G_{L'}}$ is irreducible. The extension $L'/L$ is quadratic and this restriction is automorphic, so $\rho_i|_{G_L}$ is automorphic by \cite[Lemma 2.2.2]{BLGGT} (see also \cite[Lemma 1.5]{BLGHT}); being regular algebraic over the totally real field $L$, it comes from a Hilbert eigenform. That theorem makes no assumption on the ramification of the compatible systems at the places of $S$, so it applies also when the systems are ramified above $p$, as in Theorem~\ref{thm:general}. The mechanism is the one of \cite[Proposition A.6]{EG}: the local conditions needed for the Moret-Bailly argument are arranged over an auxiliary solvable extension, which need not be split at $S$; the non-solvable extension, in which $S$ splits completely, is found for the Weil restriction of the relevant moduli scheme; and the solvable extension is removed at the end by solvable descent.

By (1), $[L:\Q]$ and $|\Sigma_L|$ are $[F:\Q]$ and $|\Sigma|$ multiplied by $[L:F]$, so the parity condition holds, $p$ is unramified in $L$, and the local fields and local representations are unchanged. By (2), $\rbar$ is absolutely irreducible on $G_{L(\zeta_p)}$ with the same image. It is modular over $L$ because $\rho_1$ is. Each $\rho_i|_{G_L}$ has the properties $(\dagger)$ over $L$, so the last claim is Lemma~\ref{lem:JL}.
\end{proof}

\subsection{The comparison}
We are in the global setting over $F$ of \S\ref{ss:red}. For $v\mid p$ let $C_{\rho,v}$ be the irreducible component of the generic fibre of $R_v^k$ containing the local point of $\rho\otimes\nu$, under the transport to determinant $\theta$; it is unique by \S\ref{ss:cris}.

\emph{Step 1: the special fibre of the component of $\rho$ is seen by weights.} Apply Lemma~\ref{lem:L} to $\rho$ alone and let $L_1$ be the field obtained. For a place $u\mid p$ of $L_1$ write $v(u)$ for the place of $F$ below it. In the setting over $L_1$, $\rho$ comes from an eigenform, so by Lemma~\ref{lem:aut}(1) the family $(C_{\rho,v(u)})_u$ is an automorphic component. Hypothesis (4) holds over $L_1$ because the local representations are the same. By Corollary~\ref{cor:unique}(2) over $L_1$, applied to tuples $(\eta_u)_u$ of irreducible components of the special fibres, we get for every $v\mid p$:
\begin{equation}\label{eq:star}
\text{every irreducible component of }\overline C_{\rho,v}\text{ lies in }H(\rbar_v).
\end{equation}

\emph{Step 2: an automorphic component over $F$ that meets it.} For each $v\mid p$ choose an irreducible component $\eta_v$ of $\overline C_{\rho,v}$. By \eqref{eq:star} and Corollary~\ref{cor:unique}(1) over $F$, there is a unique automorphic component $C_0=(C_{0,v})$ of the setting over $F$ such that $\eta_v$ is an irreducible component of $\overline C_{0,v}$ for every $v$. By Lemma~\ref{lem:aut}(1) there is an eigenform $f_0$ contributing to $M_k$ over $F$ such that the local point of $\rho_0\otimes\nu$, where $\rho_0=\rho_{f_0}$, lies on $C_{0,v}$ for every $v$.

\emph{Step 3: the two components are equal.} The representation $\rho_0$ is modular and has the properties $(\dagger)$. Apply Lemma~\ref{lem:L} to $\rho$ and $\rho_0$ and let $L_2$ be the field obtained. In the setting over $L_2$ both come from eigenforms, so by Lemma~\ref{lem:aut}(1) both families
\[
\bigl(C_{\rho,v(u)}\bigr)_{u\mid p}\qquad\text{and}\qquad\bigl(C_{0,v(u)}\bigr)_{u\mid p}
\]
are automorphic components over $L_2$. The tuple $(\eta_{v(u)})_u$ has all its entries in the sets $H$, by \eqref{eq:star}, and each entry is an irreducible component of the special fibres of both $C_{\rho,v(u)}$ and $C_{0,v(u)}$. By the uniqueness in Corollary~\ref{cor:unique}(1) over $L_2$ the two families are equal. Every $v$ has a place $u$ above it, so $C_{\rho,v}=C_{0,v}$ for every $v\mid p$.

\emph{Step 4: conclusion.} The family $(C_{\rho,v})_v$ is $C_0$, an automorphic component of the setting over $F$. By Lemma~\ref{lem:aut}(2), $\rho$ comes from an eigenform contributing to $M_k$, hence, by the Jacquet--Langlands correspondence, from a Hilbert eigenform of parallel weight $k$ that is unramified above $p$. By \S\ref{ss:red} the same holds over the original field. \qed

\begin{rem}[Lifting on a fixed component]\label{rem:thorne}
After Step 3, the conclusion can also be obtained from the modularity lifting theorem of Thorne \cite[Theorem 7.1]{Tho12}, applied to the restrictions of $\rho$ and $\rho_0$ to $G_{E_0}$ for a quadratic CM extension $E_0=FM$ as in the proof of Lemma~\ref{lem:L}, polarized by the determinant, followed by the descent of \cite[Lemma 2.2.2]{BLGGT}. Its local hypotheses hold. Above $p$, the two representations lie on the same irreducible component of the crystalline lifting ring by Step 3; passing between fixed and unrestricted determinant does not change the components \cite[Lemma 4.3.1]{EG}. At the places outside $S$ both are unramified. At $w\in\Sigma$ both are of Steinberg type, so they lie on the component given by $R_w^{\St}$, which is irreducible with regular generic fibre (Proposition~\ref{prop:St}), and a point of Steinberg type lies on no other component of the lifting ring; this is the relation $\rho_0|_{G_{F_w}}\leadsto\rho|_{G_{F_w}}$ of \cite[Definition 3.13]{Tho12}. No change of level is involved: the form $f_0$ lives on the quaternion algebra ramified at $\Sigma$, so it is of Steinberg type exactly where $\rho$ is. We have deduced Step 4 from Lemma~\ref{lem:aut}(2) instead, since the patched module is already available. In either form, the last step is a lifting theorem on a fixed component; the content of the proof is in Steps 1 to 3, which produce a modular lift of $\rbar$ on the component of $\rho$.
\end{rem}

\begin{rem}
Potential modularity is used only in Lemma~\ref{lem:L}, to place $\rho$ in a compatible system. The fields $L_1$ and $L_2$ are not solvable over $F$, and no automorphic form is descended from them: what is descended in Step 3 is the equality $C_{\rho,v}=C_{0,v}$, a local statement.
\end{rem}

\subsection{A variant under a uniqueness hypothesis}
The comparison also gives a statement in which the weight is arbitrary, apart from the absence of Steinberg weights, when there is a single automorphic component.

\begin{prop}\label{prop:unique}
Fix a global setting of weight $k$ over $F$. Assume that, for every $v\mid p$, no Serre weight in $W(\rbar_v)$ that is a Jordan--H\"older factor of $W_{k,v}$ is Steinberg. Assume that the set $\cA$ of automorphic components has exactly one element; this holds, for instance, if exactly one system of Hecke eigenvalues occurs in $M_k\otimes_{\cO}\overline\Q_p$. Then every potentially modular lift $\rho$ of $\rbar$ with the properties $(\dagger)$ comes from an eigenform contributing to $M_k$. In particular, if only one system of eigenvalues occurs in $M_k$, then $\rho$ is the Galois representation of the corresponding eigenform.
\end{prop}

There is no hypothesis on the multiplicities of the Serre weights in $W_{k,v}$.

\begin{proof}
By Lemma~\ref{lem:aut}(1) every automorphic component carries an eigenform, and the local points of an eigenform lie on a single family of components; so $\cA$ has at most as many elements as there are systems of eigenvalues in $M_k$, and it is non-empty when $M_k\neq0$. This gives the second sentence of the statement.

Let $C_0=(C_{0,v})$ be the element of $\cA$, and let $f_0$ be an eigenform contributing to $M_k$ whose representation $\rho_0$ has its local points on $C_0$. For $v\mid p$ put
\[
s_v=\sum_{\sigma_v\in W(\rbar_v)\cap\mathrm{JH}(W_{k,v})}n_{k,v}(\sigma_v)\,\Cs_{\sigma_v},
\]
a cycle on $X_v$ that depends only on $k$ and $\rbar_v$. By Lemma~\ref{lem:cycles}(2), the weights $\sigma$ with $M_\infty^\sigma\neq0$ are those with $\sigma_v\in W(\rbar_v)\cap\mathrm{JH}(W_{k,v})$ for all $v$. By hypothesis they are non-Steinberg at every $v$, so Lemma~\ref{lem:cycles}(1) and (3), with $n_k(\sigma)=\prod_vn_{k,v}(\sigma_v)$, give after cancelling $\cD_\Sigma$
\begin{equation}\label{eq:uniqueF}
\prod_{v\mid p}Z(\overline C_{0,v})=\prod_{v\mid p}s_v .
\end{equation}
Expanding both sides as in \eqref{eq:expand} and using Lemma~\ref{lem:tuples}, the two families of multiplicities have the same products over all tuples. Since the left side is non-zero, it follows that $Z(\overline C_{0,v})=c_vs_v$ for positive rational numbers $c_v$ with $\prod_vc_v=1$.

Apply Lemma~\ref{lem:L} to $\rho$ and $\rho_0$, and let $L$ be the field obtained, with set of automorphic components $\cA_L$. The local data over $L$ are those over $F$, so the same computation gives
\[
\sum_{T\in\cA_L}\ \prod_{u\mid p}Z(\overline T_u)=\prod_{u\mid p}s_{v(u)} .
\]
The family $T_0=(C_{0,v(u)})_u$ is in $\cA_L$ by Lemma~\ref{lem:aut}(1), and every place $v$ of $F$ above $p$ has $[L:F]$ places of $L$ above it, so
\[
\prod_{u\mid p}Z(\overline C_{0,v(u)})=\Bigl(\prod_{v\mid p}c_v\Bigr)^{[L:F]}\prod_{u\mid p}s_{v(u)}=\prod_{u\mid p}s_{v(u)} .
\]
Hence the sum of $\prod_uZ(\overline T_u)$ over the $T\in\cA_L$ different from $T_0$ is zero. Each of these terms is a non-zero effective cycle, so $\cA_L=\{T_0\}$. By Lemma~\ref{lem:aut}(1) the family $(C_{\rho,v(u)})_u$ of the components of $\rho$ over $L$ is in $\cA_L$, so it is $T_0$, and $C_{\rho,v}=C_{0,v}$ for every $v\mid p$. By Lemma~\ref{lem:aut}(2), $\rho$ comes from an eigenform contributing to $M_k$.
\end{proof}

\begin{rem}
Proposition~\ref{prop:unique} is a modularity lifting statement with no condition on the multiplicities; the price is the uniqueness hypothesis. That hypothesis can be checked by computing a space of Hilbert modular forms, but it is unlikely to hold when $k$ is large compared with $p$: the number of eigenforms of weight $k$ grows with $k$, while the number of residual representations is bounded. The proposition is meant for situations such as the base cases of a proof of modularity by propagation along a chain of congruences. There $\rho$ is a member of a compatible system, hence potentially modular, and its traces are not known, so the method of Faltings, Serre and Livn\'e is not available; one wants to identify $\rho$ with the unique eigenform of the same weight and level whose reduction is $\rbar$.
\end{rem}

\begin{rem}
In Proposition~\ref{prop:unique} the level is that of a global setting: the representations are unramified outside $p$ and $\Sigma$, of Steinberg type at $\Sigma$, and the conditions of Definition~\ref{def:setting} hold at $\Sigma$. In principle the same result holds for a general level, with the component of $\rho$ fixed at each place of ramification away from $p$, and with uniqueness in the corresponding space of forms. In the proof of Theorem~\ref{thm:main} the general case is reduced to a global setting by a solvable base change, but uniqueness is not preserved by base change. So one would have to carry out the constructions of Section~\ref{sec:global} directly over $F$, with inertial types at the places away from $p$ as in \cite[\S 5]{GK}. Since this means generalizing a good part of those constructions, which we have only made in the setting above, we do not give the details.
\end{rem}

\section{Multiplicity-free weights}\label{sec:weights}

In this section $p$ is an odd prime, $q=p^f$, and the embeddings of $\F_q$ in $\overline\F_p$ are indexed by $j\in\Z/f$ so that $\kappa_{j+1}=\kappa_j^{\,p}$, as in \S\ref{ss:introgeneral}; thus the Frobenius twist moves $j$ to $j+1$. For an algebraic representation $V$ of $\GL_2$ we write $V_j$ for the representation of $\GL_2(\F_q)$ obtained through the embedding $j$, so that $(V^{(p)})_j=V_{j+1}$ and $(\det)_j=\det^{p^j}$. We write $L(a)=\Sym^a$ for $0\le a\le p-1$. A Serre weight is
\[
F(d,t)={\det}^{t}\otimes\bigotimes_{j}L(d_j)_j,\qquad 0\le d_j\le p-1,\quad t\in\Z/(q-1),
\]
and two Serre weights are isomorphic exactly when they have the same digits $d$ and the same $t$.

\subsection{The criterion}
Let $n=(n_j)_{j\in\Z/f}$ be integers with $0\le n_j<p^2$, and write
\[
n_j=a_j+b_jp,\qquad 0\le a_j,b_j\le p-1,\qquad W_n=\bigotimes_{j}(\Sym^{n_j})_j .
\]
For parallel weight $k$ we have $n_j=k-2$ for all $j$ and $W_n=W_k$. We say that $j$ is \emph{flexible} if $b_j\ge1$ and $a_j\le p-2$.

\begin{prop}\label{prop:digits}
Assume that for every $j\in\Z/f$:
\begin{enumerate}[label=\textup{(\roman*)}]
\item $a_j+b_{j-1}\le p-1$;
\item if $j$ is flexible, then $b_{j-1}\le a_j+1$.
\end{enumerate}
Then every Jordan--H\"older factor of $W_n$ occurs exactly once. Moreover $W_n$ has a Steinberg factor if and only if $a_j+b_{j-1}=p-1$ for every $j$.
\end{prop}

The Jordan--H\"older factors are listed in \eqref{eq:list} below.

\begin{proof}
\emph{Step 1: one symmetric power.} Let $n=a+bp$ with $0\le a,b\le p-1$. As a representation of the algebraic group $\GL_2$, $\Sym^n$ has the composition factor $L(a)\otimes L(b)^{(p)}$, once, and, if $b\ge1$ and $a\le p-2$, the composition factor $\det^{a+1}\otimes L(p-a-2)\otimes L(b-1)^{(p)}$, once, and no other. Indeed the weights of $\Sym^n$ are the $X^{n-t}Y^t$ for $0\le t\le n$, each once. The first module has the weights with $t=i+pl$, $0\le i\le a$, $0\le l\le b$. The second has the weights with $t=a+1+i'+pl'$, $0\le i'\le p-a-2$, $0\le l'\le b-1$. Writing $t=t_0+pt_1$ with $0\le t_0\le p-1$, the condition $t\le n$ means $t_1\le b$ and $t_0\le a$, or $t_1\le b-1$ and $t_0\ge a+1$. So the two lists together are the weights of $\Sym^n$, and the second is empty exactly when $a=p-1$ or $b=0$. Both modules are irreducible by Steinberg's tensor product theorem, and composition factors are determined by the formal character.

\emph{Step 2: the list.} A \emph{choice} is a family $c=(c_j)\in\{0,1\}^{\Z/f}$ with $c_j=0$ unless $j$ is flexible. For a choice $c$ put
\[
x_j=\begin{cases}a_j&c_j=0\\ p-a_j-2&c_j=1\end{cases}\qquad
y_j=\begin{cases}b_j&c_j=0\\ b_j-1&c_j=1.\end{cases}
\]
By Step 1, in the Grothendieck group of $\GL_2(\F_q)$,
\begin{align*}
W_n&=\sum_{c}\ \bigotimes_j{\det}^{c_j(a_j+1)p^j}\otimes L(x_j)_j\otimes L(y_j)_{j+1}\\
&=\sum_c\ {\det}^{\sum_jc_j(a_j+1)p^j}\otimes\bigotimes_j\bigl(L(x_j)\otimes L(y_{j-1})\bigr)_j .
\end{align*}
By (i) and (ii) we have $x_j+y_{j-1}\le p-1$ for every choice and every $j$: indeed $y_{j-1}\le b_{j-1}$, and $x_j$ is $a_j$ or, when $j$ is flexible, $p-a_j-2$. For $x+y\le p-1$ the Clebsch--Gordan formula holds in characteristic $p$: $L(x)\otimes L(y)$ has the composition factors $\det^i\otimes L(x+y-2i)$, $0\le i\le\min(x,y)$, each once, because this is an identity of formal characters and all the modules on the right are irreducible. Hence the Jordan--H\"older factors of $W_n$, with multiplicity, are the weights
\begin{equation}\label{eq:list}
F(d,t),\qquad d_j=x_j+y_{j-1}-2i_j,\qquad t=\sum_jp^j\bigl(c_j(a_j+1)+i_j\bigr),
\end{equation}
indexed by the pairs $(c,i)$ where $c$ is a choice and $0\le i_j\le\min(x_j,y_{j-1})$.

\emph{Step 3: Steinberg factors.} Suppose that $(c,i)$ gives $d_j=p-1$ for all $j$. Then $i_j=0$ and $x_j+y_{j-1}=p-1$ for all $j$. If $c_j=1$ for some $j$, then $y_j=b_j-1$, and $x_{j+1}+y_j\le p-2$ by (i) and (ii) at $j+1$, a contradiction. So $c=0$ and $a_j+b_{j-1}=p-1$ for all $j$. Conversely, in that case the pair $c=0$, $i=0$ gives a Steinberg weight.

\emph{Step 4: the pairs give different weights.} Let $(c,i)$ and $(c',i')$ give the same weight, with $x,y$ and $x',y'$ the corresponding integers. Since $p$ is odd, $x_j\equiv a_j+c_j$ and $y_{j-1}\equiv b_{j-1}+c_{j-1}$ modulo $2$, so
\[
d_j\equiv a_j+b_{j-1}+c_j+c_{j-1}\pmod2 .
\]
Hence $c_j-c'_j\equiv c_{j-1}-c'_{j-1}$ modulo $2$ for all $j$: either $c'=c$, or $c'_j=1-c_j$ for all $j$.

If $c'=c$, then $x'=x$ and $y'=y$, and the equality of the digits gives $i'=i$.

Suppose that $c'_j=1-c_j$ for all $j$, and put $\epsilon_j=1-2c_j=\pm1$. Then $x_j-x'_j=\epsilon_j(2a_j+2-p)$ and $y_j-y'_j=\epsilon_j$. The equality of the digits $d_j=d'_j$ gives
\[
2(i_j-i'_j)=\epsilon_j(2a_j+2-p)+\epsilon_{j-1},
\]
and therefore, as integers, with $j$ running over $0,\dots,f-1$ and $\epsilon_{-1}=\epsilon_{f-1}$,
\[
t-t'=\sum_{j}p^j\Bigl(-\epsilon_j(a_j+1)+i_j-i'_j\Bigr)=\frac12\sum_{j=0}^{f-1}\bigl(\epsilon_{j-1}p^j-\epsilon_jp^{j+1}\bigr)=\frac{\epsilon_{f-1}(1-q)}{2},
\]
the last sum being telescopic. This is not divisible by $q-1$, so the two weights have different twists, a contradiction.
\end{proof}

\subsection{Parallel weights: proof of Proposition \ref{prop:range}}
Let $n_j=k-2=a+bp$ for all $j$. If $b=0$ the conditions of Proposition~\ref{prop:digits} hold, $W_k$ is the irreducible weight with all digits $a$, and it is Steinberg exactly when $a=p-1$, that is, $k=p+1$. So $k\le p$ is multiplicity-free. If $b=m\ge1$, condition (i) is $a\le p-1-m$, which forces $a\le p-2$, so every $j$ is flexible and (ii) is $a\ge m-1$. A Steinberg factor occurs exactly when $a=p-1-m$. So $k$ is multiplicity-free at $v$ as soon as $m-1\le a\le p-2-m$, that is,
\[
m(p+1)+1\le k\le(m+1)p-m .
\]
This range is non-empty exactly when $m\le(p-1)/2$. \qed

\subsection{Complements}\label{ss:table}
\emph{Necessity.} For weights with all $k_j\le p^2+1$, the conditions of Proposition~\ref{prop:digits}, together with the absence of a Steinberg factor, appear to be also necessary for $W_n$ to be multiplicity-free without Steinberg factor. This was checked by computer, decomposing Brauer characters, with no exception: for $f=1$ and $p=5,7,11,13$ (all weights); for $f=2$ and $p=5,7$ (all pairs of weights); for $f=2$, $p=11$ and for $f=3$, $p=5$ (random samples of $117$ and $164$ weights). It is not proved and not used. There are multiplicity-free weights with some $k_j>p^2+1$, for instance $(k_0,k_1)=(2,k_1)$ with $27\le k_1\le30$ for $p=5$, $f=2$.

\emph{Finiteness.} For parallel weight the set of multiplicity-free $k$ is finite: all the factors of $W_k$ have the same central character, there are at most two weights with given digits and central character, and comparing dimensions gives $(k-1)^f\le2\,(p(p+1)/2)^f$.

\emph{A given residual representation.} Hypothesis (4) only concerns the weights of the given $\rhobar$ at $v$. So Theorem~\ref{thm:main} applies to some $k$ outside Proposition~\ref{prop:range}, for those $\rhobar$ whose weights in $W_k$ are non-Steinberg and occur once. For example, for $p=23$, $f=2$, $k=47$, the coefficient representation $W_k$ has factors of multiplicities $1$, $2$ and $4$. Hypothesis (4) requires that its intersection with $W(\rbar)$ consist only of the factors of multiplicity $1$; the character calculation alone does not assert the existence of a local lift satisfying this condition.

\section{Non-parallel weights and potentially crystalline types}\label{sec:general}

The proof of Theorem~\ref{thm:main} uses the parallel weight and the crystalline condition only through the lattice $L_k$, the ring $R^k$ and the determinant. In this section we fix the notation of Theorem~\ref{thm:general}, prove it by indicating the changes, and prove Corollary~\ref{cor:nonparallel}.

\subsection{Notation}\label{ss:notgeneral}
Let $p\ge5$ be unramified in the totally real field $F$, and let $\rho\colon G_F\to\GL_2(\overline\Q_p)$ be continuous and unramified outside finitely many places. Assume that for every $v\mid p$ the restriction $\rho|_{G_{F_v}}$ is potentially crystalline, with two distinct Hodge--Tate weights
\[
h_\kappa\;<\;h_\kappa+k_\kappa-1\qquad(k_\kappa\ge2)
\]
at every embedding $\kappa\colon F_v\to E$. We call $\lambda_v=(h_\kappa,k_\kappa)_\kappa$ its \emph{Hodge type} and write $\tau_v$ for its inertial type, a representation of the inertia group $I_{F_v}$ with open kernel. The determinant of $\rho$ is a de Rham character of the Galois group of a totally real field, so it is the product of a character of finite order and a power of $\eps$; hence there is an integer $w$ with $2h_\kappa+k_\kappa-1=w-1$ for all $v$ and $\kappa$, and all the $k_\kappa$ have the parity of $w$.

Let $\sigma(\tau_v)$ be the coefficient type of \cite[Theorem 2.1.3]{GK}, in its potentially crystalline form. It is the dual of the potentially crystalline type in \cite[Theorem 2.1.1]{Kis10}. With the local Langlands normalization $r_p$ of \cite{GK}, an irreducible smooth representation $\pi$ of $\GL_2(F_v)$ of infinite dimension satisfies
\[
\operatorname{Hom}_{\GL_2(\cO_{F_v})}\bigl(\sigma(\tau_v),\pi^\vee\bigr)\ne0
\]
if and only if $r_p(\pi)$ has restriction to inertia $\tau_v$ and monodromy zero; this Hom space then has dimension one. Equivalently, $\pi$ contains $\sigma(\tau_v)^\vee$. This is the crystalline form of Henniart's correspondence \cite[Appendix]{BM}. Put
\[
\sigma(\lambda_v,\tau_v)\;=\;\sigma(\tau_v)\otimes\bigotimes_{\kappa\colon F_v\to E}\bigl(\Sym^{k_\kappa-2}\otimes{\det}^{h_\kappa}\bigr)E^2 ,
\]
and let $\overline{\sigma(\lambda_v,\tau_v)}$ be the semisimplification of the reduction of a $\GL_2(\cO_{F_v})$-stable lattice. Its Jordan--H\"older factors are Serre weights at $v$.

For $\tau_v$ trivial, $k_\kappa=k$ and $h_\kappa=0$ for all $\kappa$, the representation $\overline{\sigma(\lambda_v,\tau_v)}$ is $W_{k,v}$ and Definition~\ref{def:mfgeneral} is Definition~\ref{def:mf}. For a common $h_\kappa=h\ne0$, the coefficient representation is a determinant twist of $W_{k,v}$, and the corresponding comparison is with Definition~\ref{def:mf} for $\rbar\otimes\bar\eps^{\,h}$, after shifting the Hodge weights to $0,k-1$. The weight of the Hilbert modular form in Theorem~\ref{thm:general} is $((k_\kappa)_\kappa,w)$.

\subsection{Proof of Theorem \ref{thm:general}}
The proof of Theorem~\ref{thm:main} applies with the following changes.

\emph{Local rings.} For $v\mid p$, replace $R_v^k$ by the ring $R_v^{\lambda,\tau}$: the reduced, $\cO$-flat quotient of the fixed-determinant framed deformation ring of $\rbar_v$ whose points in finite extensions of $E$ are the potentially crystalline lifts of Hodge type $\lambda_v$ and inertial type $\tau_v$ \cite{Kis08}. When nonzero, its generic fibre is formally smooth and equidimensional of dimension $3+[F_v:\Q_p]$ (\cite[Theorem 3.3.8]{Kis08}; see \cite[Theorem 1.2.2]{Kis10}). So \S\ref{ss:cris} holds for it without change: a point of the generic fibre lies on one component, and the multiplicities $m(C;\eta)$ are defined.

\emph{Determinants and global settings.} In Definition~\ref{def:setting}, the last item becomes: an integer $w$ and a character $\psi$ of $G_F$ of finite order, unramified outside $p$, such that $\det\rbar$ is the reduction of $\psi\eps^{1-w}$. The character $\psi$ may now be ramified above $p$, where its restriction to inertia is $\det\tau_v$. Put $\theta_\lambda=\psi\eps^{1-w}$, let $\psi_2$ be the Teichm\"uller lift of $\det\rbar\cdot\bar\eps$, put $\theta=\psi_2\eps^{-1}$, and let $\nu$ be the character, trivial modulo $\vp$, with $\nu^2=\theta/\theta_\lambda$ (Lemma~\ref{lem:twist}). It is unramified outside $p$. The character $\psi_2$ is totally even, of order prime to $p$ and unramified outside $p$, so \S\ref{ss:BT} and the category $\cC$ are unchanged.

\emph{Modular forms.} Let $L_{\lambda,\tau}$ be a lattice in $\bigotimes_{v\mid p}\sigma(\lambda_v,\tau_v)$ with the action twisted by $\nu\circ\Art_F\circ\det$. The centre $Z_p$ acts on $\bigotimes_v\sigma(\lambda_v,\tau_v)$ through $\psi\eps^{2-w}\circ\Art_F$, by the compatibility of the inertial correspondence with central characters and the relation $2h_\kappa+k_\kappa=w$. So the computation of Lemma~\ref{lem:twistforms} shows that $L_{\lambda,\tau}$ is an object of $\cC$, and that multiplication by $\nu\circ\Art_F\circ\Nrd$ identifies $S(L_{\lambda,\tau})$ with the space of forms of weight $\bigotimes_v\sigma(\lambda_v,\tau_v)$ and central character $\psi\eps^{2-w}$; the only properties of $\nu$ used there are that it is unramified outside $p$ and that $\nu^2=\theta/\theta_\lambda$. Put $M_{\lambda,\tau}=S(L_{\lambda,\tau})_\fm$. The properties $(\dagger)$ are replaced by:
\begin{itemize}
\item[$(\dagger_{\lambda,\tau})$] the determinant is $\theta_\lambda$ and the representation is unramified outside $S$; it is potentially crystalline of Hodge type $\lambda_v$ and inertial type $\tau_v$ at every $v\mid p$; inertia acts unipotently and non-trivially at every place of $\Sigma$.
\end{itemize}
By local-global compatibility at $p$ \cite{Sai09,Ski09} and the characterization of $\sigma(\tau_v)$ recalled above, the Galois representations attached to eigensystems in $M_{\lambda,\tau}$, after twisting by $\nu^{-1}$, have the properties $(\dagger_{\lambda,\tau})$. Lemma~\ref{lem:JL} holds for lifts with these properties, with the same proof.

\emph{Patching.} Proposition~\ref{prop:patch} holds for $d=(\lambda,\tau)$, with $\Rloc^{\lambda,\tau}$ defined by the rings $R_v^{\lambda,\tau}$. The same weight and type filtration is described in \cite[3.2.3]{Kis10} for a lattice in $\sigma(\lambda_v,\tau_v)$, under its additional assumption of local absolute irreducibility and with one place above $p$. In the present setting it follows from the functor construction of Proposition~\ref{prop:patch}: the graded pieces depend only on the coefficient Serre weights, and the arbitrary regular weight and inertial type enter through (F4). In its proof, (F1)--(F3) do not depend on $d$; (F4) holds by the previous paragraph; the dimension count \eqref{eq:dim} is the same; and the rank is $2$ because $\sigma(\tau_v)^\vee$ occurs once in the smooth local component at $v$, equivalently $\sigma(\tau_v)$ occurs once in its dual.

\emph{The cycle identity.} Let $n_{\lambda,\tau}(\sigma)$ be the multiplicity of $\sigma$ in the reduction of $L_{\lambda,\tau}$; it is the product over $v$ of the multiplicities of $\sigma_v$ in $\overline{\sigma(\lambda_v,\tau_v)}$. Define $H(\rbar_v)$ as in Definition~\ref{def:H}, with the Jordan--H\"older factors of $\overline{\sigma(\lambda_v,\tau_v)}$ in place of those of $W_k$. Then Lemmas~\ref{lem:aut} and \ref{lem:cycles}, Proposition~\ref{prop:tuple} and Corollary~\ref{cor:unique} hold with $n_{\lambda,\tau}$ in place of $n_k$, with the same proofs: Lemma~\ref{lem:cycles}(3) only involves Serre weights and tame types of weight $0$.

\emph{The reduction and the comparison.} In \S\ref{ss:red}, $\det\rho=\psi\eps^{1-w}$ with $\psi$ of finite order, as explained above, and over $F_1$ the character $\psi$ is unramified outside $p$. In Lemma~\ref{lem:L} the places above $p$ split completely in $L$, so the local fields, the local residual representations, the Hodge types and the inertial types above $p$ are those of $F$, and hypothesis (4) holds over $L$. Steps 1 to 4 of the comparison are unchanged. \qed

\begin{prop}\label{prop:uniquegeneral}
Fix a global setting with the changes above, for Hodge types $\lambda_v$ and inertial types $\tau_v$. Assume that, for every $v\mid p$, no Serre weight in $W(\rbar_v)$ that is a Jordan--H\"older factor of $\overline{\sigma(\lambda_v,\tau_v)}$ is Steinberg. Assume that there is exactly one automorphic component; this holds, for instance, if exactly one system of Hecke eigenvalues occurs in $M_{\lambda,\tau}\otimes_{\cO}\overline\Q_p$. Then every potentially modular lift of $\rbar$ with the properties $(\dagger_{\lambda,\tau})$ comes from an eigenform contributing to $M_{\lambda,\tau}$.
\end{prop}
\begin{proof}
The proof is that of Proposition~\ref{prop:unique}, with the following changes: $M_k$ is replaced by $M_{\lambda,\tau}$, the properties $(\dagger)$ by $(\dagger_{\lambda,\tau})$, the multiplicity $n_k$ by $n_{\lambda,\tau}$, and the cycle $s_v$ by the sum of the cycles $n_{\lambda,\tau,v}(\sigma_v)\,\Cs_{\sigma_v}$ over the Serre weights $\sigma_v$ in $W(\rbar_v)$ that are Jordan--H\"older factors of $\overline{\sigma(\lambda_v,\tau_v)}$, where $n_{\lambda,\tau,v}(\sigma_v)$ is the multiplicity of $\sigma_v$ in $\overline{\sigma(\lambda_v,\tau_v)}$. The argument only uses Lemmas~\ref{lem:tuples}, \ref{lem:aut}, \ref{lem:cycles} and \ref{lem:L}, which hold in this generality by the proof of Theorem~\ref{thm:general}.
\end{proof}

\begin{rem}
Observations similar to those in the two remarks following Proposition~\ref{prop:unique} apply here.
\end{rem}

\subsection{Proof of Corollary \ref{cor:nonparallel}}
Here $\tau_v$ is trivial, $\sigma(\tau_v)$ is the trivial representation, and $\overline{\sigma(\lambda_v,\tau_v)}$ is the twist of the representation $W_n$ of Section~\ref{sec:weights}, with $n_j=k_j-2$, by a character of $\det$. By Proposition~\ref{prop:digits} and conditions (i)--(iii), it has no multiplicities and no Steinberg factor. So hypothesis (4) of Theorem~\ref{thm:general} holds for every residual representation. \qed

\emph{Proof of Corollary~\ref{cor:partial}.} We check the conditions of Corollary~\ref{cor:nonparallel}. If $k_j=2$ then $a_j=b_j=0$. Condition (i): if $k_j=2$ it reads $b_{j-1}\le p-1$; if $k_j>2$, then $k_{j-1}=2$ by the hypothesis at the index $j-1$, so $b_{j-1}=0$ and it reads $a_j\le p-1$. Condition (ii): if $b_j\ge1$ then $k_j>2$, so $b_{j-1}=0\le a_j+1$. Condition (iii): it holds at every $j$ if all the weights are $2$. Otherwise take $j$ with $k_j>2$. Since $k_j-2\le p^2-2$, we have $a_j<p-1$ or $b_j<p-1$. In the first case $a_j+b_{j-1}=a_j<p-1$. In the second, $k_{j+1}=2$, so $a_{j+1}+b_j=b_j<p-1$. \qed

We also check the two other families of weights mentioned in the introduction.
\begin{itemize}
\item If $2\le k_j\le p+1$ for all $j$, all the $b_j$ vanish, (i) and (ii) hold, and $\overline{\sigma(\lambda_v,\tau_v)}$ is a single Serre weight; (iii) says that $k_j\le p$ for at least one $j$.
\item If $f_v=2$, $k_0\le p+1$ and $k_1\le p(p+2-k_0)$, then $b_0=0$, $b_1\le p-1-a_0$, and $a_1\le p-2$ when $b_1=p-1-a_0$. So (i) holds; (ii) is empty at $j=0$ and reads $0\le a_1+1$ at $j=1$; and (iii) holds because $a_0+b_1=p-1$ forces $a_1+b_0=a_1\le p-2$.
\end{itemize}

\subsection{Remarks on other local conditions}
\begin{rem}[Other tame types]
For a nonscalar inertial type there is no general criterion comparable to Proposition~\ref{prop:digits} in this paper, and hypothesis (4) must be checked for the particular representation. The following observations concern the stronger condition that the whole reduction has distinct factors and no Steinberg factor. For $f_v=1$ and $p\in\{7,11\}$, a nonscalar tame principal series type can be written, up to twist and permutation, as $1\oplus\om^c$ with $1\le c\le(p-1)/2$. For a tame cuspidal type $\eta\oplus\eta^p$, write $\eta=\widetilde\omega_2^a$, where $\widetilde\omega_2$ is a fundamental character of level two with $\widetilde\omega_2^{p+1}=\om$. Normalize the class of $a$ modulo $p+1$, up to sign, to $1\le c\le(p+1)/2$. With these conventions the character computations give the condition $k-1\le c$ for $\overline{\sigma(\tau)\otimes\Sym^{k-2}}$ to have distinct factors and no Steinberg factor. The normalization is essential: for $p=7$, the principal series type $1\oplus\om^5$ at $k=3$ has a Steinberg constituent, although $k-1\le5$.

For $f_v=2$ and $p=5$, the same condition holds for every nonscalar tame type when $k=2$; at $k=3$ it holds for $4$ of the $12$ principal series types and $5$ of the $13$ cuspidal types, counted up to twist; at $k=4$ it holds for one cuspidal type. For $k\ge5$ it holds for none of these nonscalar types: the sum of the dimensions of all Serre weights with a fixed central character is at most $15^2+3^2=234$, whereas the coefficient representation has dimension at least $24(k-1)^2\ge384$. Scalar types are excluded from these counts: their coefficient types are character twists, and reduce to the crystalline calculation. The finite character computations in this paragraph are not used in the proof.
\end{rem}

\begin{rem}[Semistable representations]
No extension of the theorem to representations that are semistable with nonzero monodromy above $p$ is proved here. The relevant representation of $\GL_2(\cO_{F_v})$ is the tensor product of the Steinberg representation of $\GL_2(k_v)$ with the algebraic weight. In all the cases computed ($p\in\{5,7,11\}$, $f_v\in\{1,2\}$, parallel weight $2\le k\le7$), its reduction has a factor of multiplicity at least $2^{f_v}$ or a Steinberg factor.
\end{rem}

\begin{rem}[Ramified primes]
The assumption that $p$ is unramified in $F$ is used in Section~\ref{sec:weights} and to simplify the notation. The sources \cite[\S 5]{GK}, \cite{CEGS} and \cite[(2.1)--(2.2.9)]{Kis09} allow an arbitrary totally real field, so Theorem~\ref{thm:general} should hold in general, with $\overline{\sigma(\lambda_v,\tau_v)}$ defined in the same way. This has not been checked in detail. When the ramification index at $v$ is at least $3$, a tensor product of three non-trivial symmetric powers at the same residual embedding always has multiplicities, so hypothesis (4) can only hold for very special weights.
\end{rem}

\subsection*{Acknowledgments}
The author used Claude, an AI model developed by Anthropic, as an assistant during the preparation of this paper: for discussing and checking the arguments, for searching and verifying the literature, for adversarial reviews of successive drafts, and for help with writing and typesetting. All mathematical statements and proofs were checked by the author, who takes full responsibility for the content of the paper.

\end{document}